\documentclass[11pt,twoside,capitalise]{extarticle}
\usepackage[utf8]{inputenc}
\usepackage{color}
\definecolor{scaleblue}{rgb}{0.15625, 0.398438, 0.640625}
\definecolor{scaleorange}{rgb}{0.832031, 0.46875, 0.148438}
\definecolor{scaleteal}{rgb}{0.0898438, 0.542969, 0.527344}
\definecolor{scaleviolet}{rgb}{0.476562, 0.335938, 0.632812}
\usepackage{float}
\usepackage{units}
\usepackage{mathrsfs}
\usepackage{mathtools}
\usepackage{amsmath}
\usepackage{amsthm}
\usepackage{amssymb}
\usepackage{geometry}
\usepackage{microtype}
\usepackage[bookmarks=false,
 breaklinks=false,pdfborder={0 0 1},backref=false,colorlinks=true]
 {hyperref}
\hypersetup{
 pdfkeywords={Planar Brownian motion, exit time, Dirichlet heat kernel, schlicht domain, Koebe function, Hayman index, heat equation},
 allcolors=blue}

\makeatletter
\@ifundefined{date}{}{\date{}}

\usepackage{amsmath,amssymb,graphicx,tikz}
\usepackage{mlmodern}   
\usepackage{mathtools}

\usepackage[mathdesign=Garamond,TeX]{mathgreeks}

\mathgreeksfont{enc=OML,fam=mdugm,series=b,shape=n}

\input{omlmdugm.fd}
\DeclareFontShape{OML}{mdugm}{m}{it}
  {<-> s * [0.93] mdugmri7m}{}
\DeclareFontShape{OML}{mdugm}{m}{n}
  {<-> s * [0.93] mdugmr7m}{}

\usepackage{pdfrender}

\usepackage[scr=boondoxo]{mathalpha}

\usepackage{xcolor}
\usepackage{graphicx}
\usepackage{tikz}
\usepackage{float}
\usepackage{verbatim}
\usetikzlibrary{arrows.meta}

\definecolor{scaleblue}{rgb}{0.15625,0.398438,0.640625}
\definecolor{scaleorange}{rgb}{0.832031,0.46875,0.148438}
\definecolor{scaleteal}{rgb}{0.0898438,0.542969,0.527344}
\definecolor{scaleviolet}{rgb}{0.476562,0.335938,0.632812}

\usepackage{tikz}
\usepackage{graphicx}\usepackage{tikz}\usetikzlibrary{arrows.meta}

\numberwithin{equation}{section}
\newtheorem{theorem}{Theorem}[section]
\theoremstyle{definition}
\newtheorem{example}[theorem]{Example}\theoremstyle{remark}
\newcommand{\C}{\mathbb C}
\newcommand{\D}{\mathbb D}
\newcommand{\R}{\mathbb R}
\newcommand{\E}{\mathbf E}
\newcommand{\Sc}{\mathcal S}

\newcommand{\dd}{\,d}

\DeclareMathOperator{\Ree}{Re}

\DeclareMathOperator{\dist}{dist}

\providecommand{\theoremname}{Theorem}
\theoremstyle{plain}
\newtheorem{thm}{\protect\theoremname}

\usepackage{titlesec}

\AddToHook{cmd/appendix/after}{%
  \titleformat{\section}
    {\normalfont\Large\bfseries}
    {Appendix~\thesection.}{0.5em}{}
}

\makeatother

\providecommand\theoremname{Theorem}
\providecommand\corollaryname{Corollary}
\theoremstyle{plain}
\newtheorem{cor}[thm]{\protect\corollaryname}
\providecommand\lemmaname{Lemma}
\newtheorem{lem}[thm]{\protect\lemmaname}
\providecommand\remarkname{Remark}
\theoremstyle{remark}
\newtheorem{rem}[thm]{\protect\remarkname}

\providecommand\propositionname{Proposition}
\theoremstyle{plain}
\newtheorem{prop}[thm]{\protect\propositionname}
\usepackage{cleveref}
\AddToHook{env/cor/begin}{\crefalias{thm}{cor}}
\AddToHook{env/lem/begin}{\crefalias{thm}{lem}}
\AddToHook{env/rem/begin}{\crefalias{thm}{rem}}
\AddToHook{env/example/begin}{\crefalias{thm}{example}}
\AddToHook{env/prop/begin}{\crefalias{thm}{prop}}
\crefname{cor}{corollary}{corollaries}
\Crefname{cor}{Corollary}{Corollaries}
\crefname{example}{example}{examples}
\Crefname{example}{Example}{Examples}
\crefname{lem}{lemma}{lemmas}
\Crefname{lem}{Lemma}{Lemmas}
\crefname{prop}{proposition}{propositions}
\Crefname{prop}{Proposition}{Propositions}
\crefname{rem}{remark}{remarks}
\Crefname{rem}{Remark}{Remarks}
\crefname{thm}{theorem}{theorems}
\Crefname{thm}{Theorem}{Theorems}

\begin{document}
\title{From Conformal Growth to Brownian Survival: The Hayman Index and Heat-Kernel
Asymptotics}
\author{Maher Boudabra \thanks{Monastir Preparatory Engineering Institute, Monastir University. Tunisia
\protect \\
\protect\href{mailto:maher.boudabra@ipeim.u-monastir.tn}{maher.boudabra@ipeim.u-monastir.tn}} }
\maketitle
\begin{abstract}
Let $f$ be a normalized univalent function on the unit disc $\mathbb{D}$,
and put $U=f(\mathbb{D})$. We investigate the large-time behaviour
of planar Brownian motion killed upon leaving $U$. We establish the
existence of a nonnegative harmonic function $A_{U}$, satisfying
$A_{U}(0)=\sqrt{\alpha(f)}$, where $\alpha(f)$ is the Hayman index
of $f$, such that
\[
\boxed{\lim_{t\to\infty}t^{1/4}\mathbf{P}_{x}(T_{U}>t)=\frac{2^{1/4}}{\sqrt{\pi}\,\Gamma(3/4)}A_{U}(x)}
\]
and
\[
\boxed{\lim_{t\to\infty}t^{3/2}p_{U}(t,x,y)=\frac{A_{U}(x)A_{U}(y)}{(2\pi)^{3/2}}},
\]
where $p_{U}$ is the Dirichlet heat kernel associated with the generator
$\tfrac{1}{2}\Delta$. For positive Hayman index, we explicitly identify
the harmonic profile through the Poisson kernel associated with the
direction of maximal growth of $f$. As a consequence, for every Schlicht
domain $U$, Brownian motion started at the origin is at least as
likely to remain in the Koebe domain as in $U$ for all sufficiently
large times, with strict inequality unless $U$ is a rotation of the
Koebe domain. This resolves the remaining part of a conjecture of
Betsakos, Boudabra and Markowsky. (whose origins trace back to the
work of B. Davis and McConnell). We also derive asymptotic formulas
for the heat flow with compactly supported initial data and for the
total remaining heat.
\end{abstract}
$\textbf{Keywords:}$ Planar Brownian motion, exit-time asymptotics,
survival probability, Schlicht domains, Hayman index, Koebe function,
Green function, Dirichlet heat kernel, extremal problems.\\
$\textbf{2020 Mathematics Subject Classification:}$ Primary 60J65;
Secondary 30C55, 35K08, 60J45, 35B40.

\tableofcontents{}

\section{Introduction and main results}

Stopping-time tails can reveal structure that a mean lifetime misses.
A process may stop almost surely and still have an infinite mean stopping
time. The rate of decay of its tail can then determine which fractional
moments remain finite. For planar Brownian motion, Burkholder \cite{Burkholder77}
showed that the finiteness of these moments is tied to Hardy-space
membership of the conformal map onto the domain. Bañuelos and Smits
\cite{BanuelosSmits97} showed how the geometry of a cone enters the
leading term of its Brownian survival probability. The corresponding
questions in space can have equally concrete geometric consequences. 

In 1979, Burgess Davis \cite{Davis79} proposed using the law of the
Brownian exit time as a measure of the size of a domain. For Schlicht
domains, he suggested that Brownian motion started at the origin might
be least likely to survive in the unit disk, at every positive time.
He also asked in what sense the Koebe function might be the largest
Schlicht function from this probabilistic point of view. McConnell
\cite{McConnell85} showed that a normalized infinite strip reverses
the proposed disc comparison at small times. He also proved that the
disc minimizes every positive moment of the exit time.

In joint work with Dimitrios Betsakos and Greg Markowsky \cite{BBM21},
we found that the slit domain $\mathcal{K}_{d}=\mathbb{C}\setminus(-\infty,-d]$
maximizes survival at every positive time among simply connected domains
with the same distance $d$ from the origin to the boundary. This
gave us a reason to expect the Koebe domain to be extremal. The Schlicht
comparison, however, fixes the conformal radius at one, while the
conformal radius of $\mathcal{K}_{d}=4d\mathcal{K}$ at the origin
is $4d$. We therefore conjectured that, for each Schlicht domain,
its survival probability would eventually lie between those of the
disc and the Koebe domain \cite{BBM21}.

In our subsequent work \cite{BBM22}, we proved the disc inequality.
After that, we kept returning to the other half of the conjecture.
Could Brownian motion survive longer in a Schlicht domain than in
the Koebe domain? The disc proof compared the bottoms of the Dirichlet
spectra and thus distinguished exponential decay rates. The Koebe
domain has a polynomial survival tail, and that comparison gives no
information at the scale of this tail. Bounded truncations seemed
a natural way to proceed, but survival in every fixed truncation decays
exponentially. Taking the long-time limit first therefore loses the
polynomial behaviour we were trying to capture. The way forward was
to rescale the domain on the spatial scale of the Brownian motion
and then control the truncation error uniformly in that rescaling.
The resulting comparison also gives a quantitative answer to Davis's
question. The ratio of the survival probability in $f(\mathbb{D})$
to that in the Koebe domain converges to $\sqrt{\alpha(f)}$, where
$\alpha(f)$ is the Hayman index of $f$, i.e. 
\[
\lim_{t\to\infty}\frac{\mathbf{P}_{0}(T_{f(\mathbb{D})}>t)}{\mathbf{P}_{0}(T_{\mathcal{K}}>t)}=\sqrt{\alpha(f)}.
\]
Thus, the same invariant that measures the maximal growth of a Schlicht
function determines its leading long-time survival probability. This
identifies the Koebe domain as the maximizer of long-time survival
under the common Schlicht normalization and explains how the asymptotic
comparison depends on the conformal map in a rigid way. Together with
the earlier extremality of the disk, it resolves the two complementary
long-time extremal questions that motivated this investigation.

To make this clear, let $(B_{t})_{t\ge0}$ be a standard planar Brownian
motion, with generator $\tfrac{1}{2}\Delta$. For a domain $V\subsetneq\C$,
write 
\[
T_{V}=\inf\{t\ge0:B_{t}\notin V\},\qquad S_{V}(t,z)=\mathbf{P}_{z}(T_{V}>t),\qquad S_{V}(t)=S_{V}(t,0)
\]
when $0\in V$. That is, $T_{V}$ is the exit time of $(B_{t})_{t\ge0}$
from $V$, and $S_{V}(t,z)$ measure the chance that $(B_{t})_{t\ge0}$
remains inside $V$ up to time $t$ after starting from $z$. In other
words, $S_{V}(t,z)$ is the survival probability. Let $p_{V}(t,x,y)$
denote the transition density of Brownian motion killed upon leaving
$V$, or equivalently the Dirichlet heat kernel for $\tfrac{1}{2}\Delta$.
For the existence and the properties of the killed transition density,
we refer the reader to \cite{Chung}. Recall the Schlicht class 
\[
\Sc=\left\{ f:\D\to\C:f\text{ is univalent},\ f(0)=0,\ f'(0)=1\right\} ,\qquad\D=\{z:|z|<1\}.
\]
A domain of the form $f(\D)$ with $f\in\Sc$, is called a Schlicht
domain. By definition, its conformal radius at the origin is one.
A distinguished member in $\Sc$ is the Koebe function, defined by
\begin{equation}
\mathscr{k}(z)=\frac{z}{(1-z)^{2}},\qquad\mathcal{K}=\mathscr{k}(\D)=\C\setminus(-\infty,-1/4].\label{eq:koebe}
\end{equation}
The range of $\mathscr{k}$ is called the Koebe domain $\mathcal{K}=\mathscr{k}(\D)=\C\setminus(-\infty,-1/4].$
To see this, observe that 
\[
\mathscr{k}(z)=\frac{1}{4}\left(\left(\frac{1+z}{1-z}\right)^{2}-1\right).
\]
Conformal invariance of planar Brownian motion \cite{Durrett84} implies,
in particular, that rotations of a Schlicht domain have the same exit-time
law when Brownian motion starts at zero. An important historical milestone
in the theory of Schlicht functions is the \emph{Bieberbach conjecture}.
Formulated in $1916$, it asserts that the Taylor coefficients of
every 
\[
f(z)=z+\sum_{n\ge2}a_{n}z^{n}\in\mathcal{S}
\]
satisfy $|a_{n}|\le n$ for all $n\ge2$, with equality (for some
$n$) only for the rotations $e^{-i\theta}\mathscr{k}(e^{i\theta}z)$
of the Koebe function. The conjecture resisted proof for nearly seventy
years, until it was settled by Louis de Branges in 1984 \cite{branges}.

For $f\in\Sc$, put 
\[
M(r,f)=\max_{|z|=r}|f(z)|.
\]
In other words, $M(r,f)$ is the maximum of $f$ on the inner circle
$\{|z|=r\}$. The growth theorem for Schlicht functions (see \cite{Duren83})
states that 
\[
\frac{|z|}{(1+|z|)^{2}}\le|f(z)|\le\frac{|z|}{(1-|z|)^{2}},\qquad z\in\mathbb{D}.
\]
On the inner circle$\left\{ |z|=r\right\} $ with $r<1$, one has
\[
(1-r)^{2}M(r,f)\leq r.
\]
In \cite{Hayman55}, Hayman established the existence of the following
limit:
\begin{equation}
\alpha(f)\coloneqq\lim_{r\uparrow1}(1-r)^{2}M(r,f)\in[0,1].\label{eq:index}
\end{equation}
The quantity $\alpha(f)$ is referred to as the Hayman index of $f$.
Obviously, A bounded Schlicht function has a zero Hayman index. Moreover,
$\alpha(f)=1$ if and only if $f$ is a rotation of the Koebe function;
see Hayman \cite{Hayman55}, Duren \cite{Duren83}, and the formulation
in Girela \cite{Girela99}. The Hayman index measures the maximal
boundary growth of a Schlicht function. For a Schlicht function $f$
with positive Hayman index, Hayman's regularity theorem guarantees
the existence of a direction of maximal growth, i.e. 
\[
\exists\xi_{0}\in\partial\D,\,\,\lim_{r\uparrow1}(1-r)^{2}|f(r\xi_{0})|=\alpha(f).
\]
In virtue of the Riemann mapping theorem, we may also define the Hayman
index of a Schlicht domain $V$ by 
\[
\alpha(V)=\alpha(f)
\]
where $f$ is the underlying Schlicht function of range $V$ (which
is unique due to the normalization $f(0)=0$ and $f^{\prime}(0)=1$).
In what follows, Hayman index of a Schlicht function $f$ or of its
Schlicht domain $f(\D)$ are used interchangeably. Interestingly,
Hayman's regularity theorem also identifies the index $\alpha(f)$
through Taylor coefficients. More precisely, if 
\[
f(z)=z+\sum^{\infty}_{n=2}a_{n}z^{n}
\]
then 
\begin{equation}
\alpha(f)=\lim_{n\to\infty}\frac{|a_{n}|}{n}.\label{eq:hayman-coefficients}
\end{equation}
See also \cite{Girela99}. The absolute values are essential: for
the rotated Koebe function $z/(1-e^{i\theta}z)^{2}$, one has $a_{n}/n=e^{i(n-1)\theta}$,
which need not converge. Recall the Taylor expansion of $\mathscr{k}$:
\[
\mathscr{k}(z)=z+2z^{2}+3z^{3}+\cdots
\]
Thus, the representation \eqref{eq:hayman-coefficients} reads as
the measure of the asymptotic growth of the Taylor coefficients of
$f$ relative to those of $\mathscr{k}$. The results of this manuscript
identifies this analytic growth invariant through the Brownian exit-time
distribution. Let 
\[
g(z)=z+\sum^{\infty}_{n=2}b_{n}z^{n}
\]
be a Schlicht function with positive $\alpha(g)$. In particular,
the coefficients $b_{n}$ are eventually nonzero. We define the paired
Hayman index of $f$ with respect to $g$ by 
\begin{equation}
L(f,g):=\lim_{n\to\infty}\left|\frac{a_{n}}{b_{n}}\right|=\lim_{r\uparrow1}\frac{M(r,f)}{M(r,g)}=\frac{\alpha(f)}{\alpha(g)}.\label{eq:coefficient-ratio-limit}
\end{equation}
$L(f,g)$ measures the asymptotic ratio of the maximum moduli of $f$
and $g$ as $|z|\to1$, and equivalently the limiting ratio of their
coefficients. Since $\alpha(\mathscr{k})=1$ then one always has
\[
L(f,\mathscr{k})=\alpha(f).
\]

The reader may wonder why the Hayman index should play any role here.
The story begun from this observation (more details in \Cref{sec:prelim}):
If $\alpha(f)>0$, let $\xi_{0}$ be the direction of maximal growth,
and otherwise ($\alpha(f)=0$) choose any $\xi_{0}\in\partial\D$.
Putting $w_{r}=f(r\xi_{0})$, we obtain
\[
\begin{aligned}\sqrt{|w_{r}|}G_{U}(0,w_{r}) & =\frac{1}{\pi}\sqrt{(1-r)^{2}|f(r\xi_{0})|}\frac{-\log r}{1-r}\\
 & \longrightarrow\frac{\sqrt{\alpha(f)}}{\pi},\qquad r\uparrow1.
\end{aligned}
\]
Thus $\sqrt{\alpha(f)}$ measures the leading Green-function amplitude
along the direction of maximal growth, providing the natural coefficient
for the subsequent survival asymptotic. Throughout this work, we repeatedly
use the constant
\[
\kappa\coloneqq\frac{2^{1/4}}{\sqrt{\pi}\Gamma(3/4)}.
\]
Now, we state the main results of this work.
\begin{thm}
\label{thm:main} Let $f\in\Sc$, and put $U=f(\D)$. Then 
\begin{equation}
\lim_{t\to\infty}t^{1/4}S_{U}(t)=\kappa\sqrt{\alpha(f)}.\label{eq:mainlimit}
\end{equation}
If $g\in\Sc$ with $\alpha(g)>0$, and $V=g(\D)$ then
\begin{equation}
\lim_{t\to\infty}\frac{S_{U}(t)}{S_{V}(t)}=\sqrt{L(f,g)}.\label{eq:mainratio}
\end{equation}
In particular
\begin{equation}
\lim_{t\to\infty}\frac{S_{U}(t)}{S_{\mathcal{K}}(t)}=\sqrt{\alpha(f)}.\label{eq:ratio with koebe}
\end{equation}
When $\alpha(f)=0$, the limit \eqref{eq:mainlimit} means $S_{U}(t)=o(t^{-1/4})$.
\end{thm}

\begin{cor}
\label{cor:koebe} For every Schlicht domain $U$ which is not a rotation
of $\mathcal{K}$, there exists $t_{0}(U)<\infty$ such that 
\begin{equation}
S_{U}(t)<S_{\mathcal{K}}(t)\qquad(t>t_{0}(U)).\label{eq:Kobe vs U}
\end{equation}
If $U$ is a rotation of $\mathcal{K}$, the two survival probabilities
agree for every $t>0$. 
\end{cor}

\begin{proof}
The non-Koebe case follows from \eqref{eq:mainratio} and $\sqrt{\alpha(U)}<1$.
The equality case follows from rotational invariance of Brownian motion. 
\end{proof}

It is easier and more convenient to interpret \Cref{cor:koebe} in
terms of long stay of Brownian motion: \\

\begin{center}
\emph{``For each Schlicht domain $U$ that is not a rotation of the
Koebe domain $\mathcal{K}$, Brownian motion started at the origin
has a strictly greater probability of remaining in $\mathcal{K}$
than in $U$ for all sufficiently large times.''}\\
\emph{}\\
\par\end{center}

There is a parallel result for the diagonal heat kernel, with a different
power of the Hayman index.
\begin{thm}
\label{thm:diagonal-introduction} For every $f\in\Sc$ and $U=f(\D)$,
\begin{equation}
\lim_{t\to\infty}t^{3/2}p_{U}(t,0,0)=\frac{\alpha(f)}{(2\pi)^{3/2}},\qquad\lim_{t\to\infty}\frac{p_{U}(t,0,0)}{p_{\mathcal{K}}(t,0,0)}=\alpha(f).\label{eq:diagonal-introduction}
\end{equation}
Again, if $U$ is not a rotation of $\mathcal{K}$, then $p_{U}(t,0,0)<p_{\mathcal{K}}(t,0,0)$
for all sufficiently large $t$. 
\end{thm}

This statement is proved in \Cref{sec:heat-kernel} as part of a more
general asymptotic at arbitrary fixed interior points. It is obtained
by extending the Green-operator argument; it is not inferred merely
by differentiating or integrating the survival asymptotic. \Cref{spatial:section}
identifies the associated harmonic spatial profile and its behavior
at finite boundary points.

The use of exit-time laws to compare Schlicht domains goes back to
Davis \cite{Davis79}. Mc Connell \cite{McConnell85} proved moment
comparisons involving the disc and showed that a disk-minimal survival
ordering cannot hold at all times. Markowsky \cite{Markowsky11} obtained
related extremal comparisons for expected exit times of conformally
truncated domains. These results distinguish different probabilistic
measures of domain size: an ordering of moments does not by itself
give a pointwise ordering of survival probabilities. Betsakos, Boudabra
and Markowsky \cite{BBM21} established that, for proper simply connected
domains containing zero, 
\begin{equation}
\dist(0,\partial U)<\dist(0,\partial W)\quad\Longrightarrow\quad\lim_{t\downarrow0}\frac{\mathbf{P}_{0}(T_{U}<t)}{\mathbf{P}_{0}(T_{W}<t)}=\infty.\label{eq:fastknown}
\end{equation}
The published version of that paper formulated the eventual disk--Koebe
comparison as Conjecture $1$ \cite{BBM21}. In survival notation,
that conjecture asks whether
\begin{equation}
S_{\D}(t)\le S_{U}(t)\le S_{\mathcal{K}}(t)\label{eq:conjecture}
\end{equation}
for all sufficiently large $t$, with the corresponding rigid equality
cases. The disc inequality was subsequently proved in \cite{BBM22},
using strict extremality of the disc for the bottom of the Dirichlet
spectrum under conformal-radius normalization. In this vein, the ordering
\eqref{eq:conjecture} was our target in order to complete the picture.
That is, \Cref{cor:koebe} supplies the remaining inequality and proves
the following statement.
\begin{cor}
\label{cor:sandwich} For every Schlicht domain $U$, there exists
$t_{0}(U)<\infty$ such that \eqref{eq:conjecture} holds for $t>t_{0}(U)$.
If $U$ is neither the disc nor a rotation of $\mathcal{K}$, both
inequalities are strict. The left equality holds identically for $U=\D$,
and the right equality holds identically for rotations of $\mathcal{K}$. 
\end{cor}

The short-time inequalities have the opposite order. The growth and
covering theorems give 
\[
\frac{1}{4}\le\dist(0,\partial U)\le1,
\]
with equality only for Koebe rotations and the disk, respectively
\cite{Duren83}. Combining $\eqref{eq:fastknown}$ with \Cref{cor:sandwich},
we obtain, for every Schlicht domain $U$ that is neither the unit
disc nor a rotation of the Koebe domain,
\begin{equation}
\begin{aligned}S_{\mathcal{K}}(t) & <S_{U}(t)<S_{\D}(t) &  & \text{for all sufficiently small }t>0,\\
S_{\D}(t) & <S_{U}(t)<S_{\mathcal{K}}(t) &  & \text{for all sufficiently large }t.
\end{aligned}
\label{eq:twoorders}
\end{equation}
Thus, the present paper completes the extremal description of Brownian
exit probabilities among Schlicht domains. For Brownian motion started
at the origin, the Koebe domain maximizes the probability of exiting
before a sufficiently small time, while the unit disc minimizes it.
For sufficiently large times, these roles reverse: the unit disc minimizes
the probability of remaining in the domain, whereas the Koebe domain
maximizes it. The comparisons are strict except in the corresponding
extremal cases, and the time thresholds depend on the domain.\\

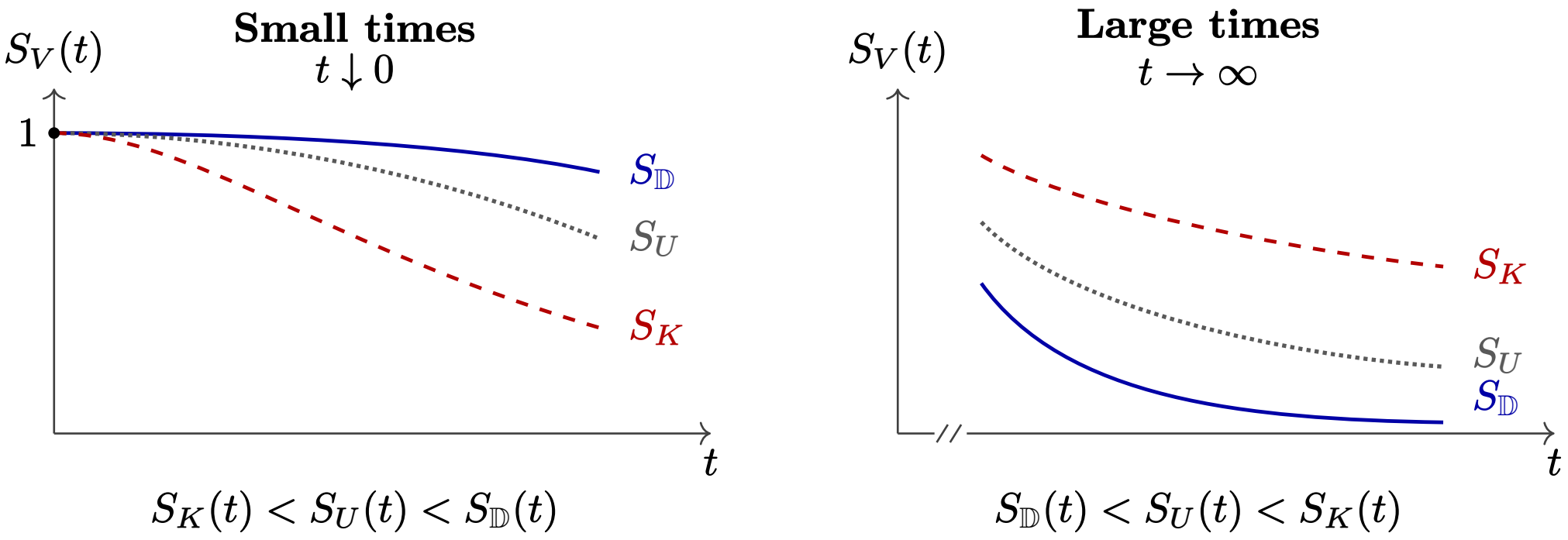
\begin{figure}[H]
\centering \begin{tikzpicture}[
  x=0.95cm,y=0.95cm,font=\small,
  survivalaxis/.style={->,draw=black!75,line width=0.5pt},
diskcurve/.style={draw=blue!65!black,line width=0.9pt},
genericcurve/.style={draw=black!65,densely dotted,line width=1pt},
koebecurve/.style={draw=red!70!black,dashed,line width=0.9pt}
]

\begin{scope}
  \node[font=\small\bfseries] at (2.7,3.65) {Small times};
  \node at (2.7,3.25) {$t\downarrow0$};

  \draw[survivalaxis]
    (0,0) -- (5.9,0) node[below] {$t$};
  \draw[survivalaxis]
    (0,0) -- (0,3.1) node[above] {$S_V(t)$};

  \node[left] at (0,2.7) {$1$};

  \draw[diskcurve] (0,2.7)
    .. controls (1.6,2.7) and (3.6,2.62) .. (4.9,2.35);

  \draw[genericcurve] (0,2.7)
    .. controls (1.5,2.7) and (3.3,2.4) .. (4.9,1.75);

  \draw[koebecurve] (0,2.7)
    .. controls (1.2,2.7) and (2.5,1.65) .. (4.9,0.95);

  \fill[black] (0,2.7) circle (1.4pt);

  \node[anchor=west,text=blue!65!black]
    at (5.02,2.35) {$S_{\mathbb{D}}$};
  \node[anchor=west,text=black!65]
    at (5.02,1.75) {$S_U$};
  \node[anchor=west,text=red!70!black]
    at (5.02,0.95) {$S_K$};

  \node at (2.7,-0.7)
    {$S_K(t)<S_U(t)<S_{\mathbb{D}}(t)$};
\end{scope}

\begin{scope}[xshift=7.2cm]
  \node[font=\small\bfseries] at (2.7,3.65) {Large times};
  \node at (2.7,3.25) {$t\to\infty$};

  \draw[draw=black!75,line width=0.5pt]
    (0,0) -- (0.33,0);
  \draw[survivalaxis]
    (0.62,0) -- (5.9,0) node[below] {$t$};
  \draw[draw=black!75,line width=0.5pt]
    (0.35,-0.08) -- (0.45,0.08)
    (0.47,-0.08) -- (0.57,0.08);

  \draw[survivalaxis]
    (0,0) -- (0,3.1) node[above] {$S_V(t)$};

  \draw[koebecurve] (0.75,2.5)
    .. controls (1.5,2.05) and (3.5,1.65) .. (4.9,1.5);

  \draw[genericcurve] (0.75,1.9)
    .. controls (1.5,1.12) and (3.5,0.7) .. (4.9,0.6);

  \draw[diskcurve] (0.75,1.35)
    .. controls (1.5,0.3) and (3.1,0.13) .. (4.9,0.1);

  \node[anchor=west,text=red!70!black]
    at (5.02,1.5) {$S_K$};
  \node[anchor=west,text=black!65]
    at (5.02,0.7) {$S_U$};
  \node[anchor=south west,text=blue!65!black]
    at (5.02,0.02) {$S_{\mathbb{D}}$};

  \node at (2.7,-0.7)
    {$S_{\mathbb{D}}(t)<S_U(t)<S_K(t)$};
\end{scope}

\end{tikzpicture} \caption{Schematic illustration of the reversal in \eqref{eq:twoorders}, for
a Schlicht domain $U$ that is neither the unit disc nor a rotation
of the Koebe domain. Here $\mathbb{D}$ denotes the unit disk. The
curve shapes are illustrative; the small- and large-time thresholds
depend on $U$.}
\label{fig:time-regime-reversal} 
\end{figure}

Along with the Hayman index, a Schlicht function $f$ has another
index, called the Hardy number \cite{Hansen}, and it is defined by
\[
h(f)=\sup\{q>0:f\in\mathbf{H}^{q}\}.
\]
The Brownian-Hardy number of a planar domain $U$, introduced in \cite{McG},
is defined by
\[
\mathcal{H}(U)=\sup\left(\{0\}\cup\{p>0:\E_{x}(T^{p}_{U})<\infty\}\right),
\]
where $x\in U$. The definition is independent of the choice of the
starting point $x$. For every Schlicht domain $U=f(\D)$, Burkholder's
equivalence theorem \cite{Burkholder77} gives 
\[
h(f)=2\mathcal{H}(U).
\]
Many non-Koebe domains have $\mathcal{H}(U)=1/4$ \cite{McG}. The
distinction between the Hayman index and the Hardy number is particularly
relevant to our investigation. Indeed, as we shall see, Schlicht domains
sharing the same Brownian-Hardy number $1/4$ may have different Hayman
indices. While the former identifies the critical exponent for the
finiteness of exit-time moments, the latter determines the exact leading
coefficient of the survival probability at the critical scale $t^{-1/4}$.\\

The proof of \Cref{thm:main} proceeds as follows. A pointwise estimate
for the Green function implies the survival theorem directly when
$\alpha(f)=0$. When $\alpha(f)>0$, scaling at the direction of maximal
growth produces the slit plane and a universal normalized Green-function
limit. We prove the corresponding limit on bounded slit-disc truncations,
including the boundary estimates required for a pole tending to the
slit tip. Convergence of ordinary Green operators then gives convergence
of killed semigroups. Integrated survival probabilities allow passage
to survival at a fixed positive time. A uniform circle-escape estimate
removes the truncation, and Brassesco's wedge asymptotic \cite{Brassesco92}
supplies the constant. Recentring gives the spatial survival profile.
Pairing two normalized Green columns with an appropriate continuous
function of the Green operator then yields the heat-kernel asymptotic,
with a separate truncation estimate of order $\varepsilon^{2}$.

Harmonic factorizations of long-time heat kernels and survival probabilities
are known for cone and multicone geometries; see Collet, Duarte, Martínez,
Prat-Waldron and San Martín \cite{Collet16}. The domains considered
here need not agree with a cone outside a compact set. The analytic
invariant $\alpha(f)$ provides the coefficient, while the Poisson
kernel at the maximal-growth direction provides the spatial factor.
For the slit model itself we use Brassesco's angular-interval formula
directly.

To preserve the continuity of the main argument, the proofs of the
auxiliary results marked with a dagger $(\dagger)$ are collected
in Appendix \Cref{sec:Remaining-proofs}.

\section{Notation and standard tools }\label{sec:Notation-and-standard}

We collect the notations and standard facts used in the manuscript.
Our conventions connect conformal mapping, Brownian occupation densities,
and the spectral theory of the Dirichlet Laplacian. 
\begin{itemize}
\item We write $B_{R}=\{z\in\C:|z|<R\}$ and denote planar Lebesgue measure
by $\dd A$. The space $C_{c}(V)$ consists of continuous functions
with compact support in $V$. Convergence in $C^{k}_{\mathrm{loc}}(V)$
means uniform convergence on every compact subset of $V$ of the functions
and all their spatial derivatives of order at most $k$. 
\item For a proper simply connected domain $V$ and $x\in V$, its conformal
radius is 
\[
r_{V}(x)=|F'(0)|,
\]
where $F:\D\to V$ is conformal and $F(0)=x$. This value is independent
of the choice of $F$. 
\item For $q>0$, the Hardy space $\mathbf{H}^{q}$ consists of analytic
functions $F$ on $\D$ satisfying 
\[
\sup_{0<r<1}\frac{1}{2\pi}\int^{2\pi}_{0}|F(re^{i\theta})|^{q}\,\dd\theta<\infty.
\]
We use this notation when discussing the relation between conformal
growth and exit-time moments; see \cite{Burkholder77}. 
\item Brownian motion has generator $\tfrac{1}{2}\Delta$. For every Greenian
planar domain $V$, the killed heat kernel and the Green function
satisfy
\[
G_{V}(x,y)=\int^{\infty}_{0}p_{V}(t,x,y)\,\dd t,\qquad-\tfrac{1}{2}\Delta_{y}G_{V}(x,y)=\delta_{x},
\]
the latter identity being understood in the distributional sense.
In particular, every proper simply connected planar domain and every
bounded planar domain is Greenian.
\item On $L^{2}(B_{\eta})$ we use the standard complex inner product 
\[
\langle u,v\rangle=\int_{B_{\eta}}\overline{u(z)}v(z)\,\dd A(z),\qquad\|u\|_{2}=\langle u,u\rangle^{1/2}.
\]
The functions paired in our proofs are real-valued, so the complex
conjugate may be omitted. For a bounded operator $\mathcal{T}$, its
operator norm is 
\[
\|\mathcal{T}\|_{\mathrm{op}}=\sup_{\|u\|_{2}=1}\|\mathcal{T}u\|_{2}.
\]
An integral operator with kernel $K\in L^{2}(B_{\eta}\times B_{\eta})$
is Hilbert-Schmidt, with 
\[
\|\mathcal{T}\|^{2}_{\mathrm{HS}}=\int_{B_{\eta}}\int_{B_{\eta}}|K(x,y)|^{2}\,\dd A(y)\,\dd A(x).
\]
Here $\mathrm{HS}$ stands for Hilbert-Schmidt, and 
\[
\|\mathcal{T}\|_{\mathrm{op}}\le\|\mathcal{T}\|_{\mathrm{HS}}.
\]
\item For a bounded domain $V\subset B_{\eta}$, define 
\[
(\mathcal{G}_{V}u)(x)=\int_{V}G_{V}(x,y)u(y)\,\dd A(y),\qquad(P^{V}_{t}u)(x)=\int_{V}p_{V}(t,x,y)u(y)\,\dd A(y),\quad x\in V,
\]
and extend the outputs by zero. On $L^{2}(V)$, 
\[
\mathcal{G}_{V}=A^{-1}_{V},\qquad P^{V}_{t}=e^{-tA_{V}},\qquad A_{V}=-\tfrac{1}{2}\Delta_{V}.
\]
The Dirichlet realization is understood through $H^{1}_{0}(V)$, the
closure of $C^{\infty}_{c}(V)$ in the Sobolev space $H^{1}(V)$.
Boundedness of $V$ gives a positive spectral gap by the Poincar\'e
inequality, so $A^{-1}_{V}$ is bounded. These inverse and exponential
identities hold on $L^{2}(V)$; the extended operators are zero on$L^{2}(B_{\eta}\setminus V)$.
In particular, 
\[
P^{V}_{t}\mathbf{1}_{B_{\eta}}=S_{V}(t,\cdot)
\]
with the same zero-extension convention. See \cite{PortStone78,Davies89}. 
\item The Green operators above are compact, nonnegative, and self-adjoint.
If $\mathcal{G}_{V}e_{j}=\mu_{j}e_{j}$, applying a continuous scalar
function $\Phi$ to $\mathcal{G}_{V}$ means that 
\[
\Phi(\mathcal{G}_{V})e_{j}=\Phi(\mu_{j})e_{j};
\]
on the kernel of $\mathcal{G}_{V}$, it acts by multiplication by
$\Phi(0)$. 
\item Carathéodory convergence is understood with respect to a specified
interior base point. The kernel of a sequence of domains is the largest
domain containing that point whose compact subsets eventually lie
in every domain of the sequence; convergence requires the same kernel
for every subsequence. We use the Carathéodory kernel theorem to pass
between this convergence and convergence of normalized conformal maps
and their inverses; see \cite{Pommerenke92}. We also use interior
estimates for the heat equation to obtain smoothly convergent subsequences
from locally bounded families of solutions on compact space-time sets;
see \cite{Evans10}. 
\end{itemize}

\section{Green functions and preliminary estimates }\label{sec:prelim}

For a domain $V$, let $p_{V}(t,x,y)$ be the transition density of
Brownian motion killed on leaving $V$. Its Green function is 
\begin{equation}
G_{V}(x,y)=\int^{\infty}_{0}p_{V}(t,x,y)\dd t.\label{eq:green}
\end{equation}
Regarding the existence of the killed transition density, we refer
the reader to \cite{Chung}. More precisely, for every Borel set $A\subset V$,
\[
\mathbf{P}_{x}(B_{t}\in A,\ t<T_{V})=\int_{A}p_{V}(t,x,y)\,\dd A(y).
\]
In infinitesimal notation, this identity reads
\[
\mathbf{P}_{x}(B_{t}\in\dd y,\ t<T_{V})=p_{V}(t,x,y)\,\dd A(y).
\]
The Green function has a probabilistic interpretation as an expected
occupation density. Indeed, $p_{V}(t,x,y)\,dA(y)$ is the infinitesimal
probability that Brownian motion started at $x$ lies near $y$ at
time $t$, without having exited $V$. Consequently, $p_{V}(t,x,y)\,dA(y)\,dt$
represents the infinitesimal contribution to the expected time spent
near $y$ during the interval $[t,t+dt]$. For every measurable set
$A\subset V$, Tonelli's theorem gives 
\[
\mathbf{E}_{x}\left(\int^{T_{V}}_{0}\mathbf{1}_{A}(B_{s})\,ds\right)=\int^{\infty}_{0}\int_{A}p_{V}(t,x,y)dA(y)\,dt=\int_{A}G_{V}(x,y)dA(y).
\]
Thus $G_{V}(x,y)$ measures the expected total occupation time per
unit area near $y$ before exit. When $A=V$ then we get 
\[
\mathbf{E}_{x}(T_{V})=\int_{V}G_{V}(x,y)\,dA(y).
\]
All Green functions in this paper use the Brownian normalization $\tfrac{1}{2}\Delta$.
We extend Green functions and killed-semigroup functions by zero outside
their domains when integrating over a common ambient set. Note The
probabilistic representation \ref{eq:green} agrees with the classical
Dirichlet Green function, normalized by 
\[
-\tfrac{1}{2}\Delta_{y}G_{V}(x,y)=\delta_{x}(y).
\]
This identification is classical; see \cite{PortStone78,Durrett84}.
For a reader-friendly account in the planar setting, including the
occupation-time interpretation and a probabilistic proof of conformal
invariance, we refer to Markowsky \cite{greg green}. Standard potential-theoretic
identities used below can be found in Port and Stone \cite{PortStone78}.
The probabilistic definition \ref{eq:green} easily implies the monotonicity
of the Green function in terms of domains. If $U\subseteq V$ then
\[
p_{U}(t,x,y)\leq p_{V}(t,x,y),
\]
and hence 
\[
G_{U}(x,y)\leq G_{V}(x,y).
\]

Since planar Brownian motion is conformally invariant (Lévy's theorem
\cite{Durrett84}), then Green function inherits this conformal invariance.
As the Green function of the unit disc with pole zero is 
\[
G_{\mathbb{D}}(0,z)=-\frac{1}{\pi}\log|z|
\]
then for a proper simply connected domain $U=f(\D)$ with $f\in\Sc$,
conformal invariance gives 
\begin{equation}
G_{U}(0,f(z))=-\frac{1}{\pi}\log|z|,\label{eq:greenconformal}
\end{equation}
or equivalently 
\[
G_{U}(0,w)=-\frac{1}{\pi}\log|f^{-1}(w)|.
\]
The Green function is symmetric, is harmonic away from its pole, and
decreases when the domain is decreased. It vanishes at every finite
boundary point of a proper simply connected planar domain. For the
needed assertion, let $\psi:U\to\D$ be a conformal inverse taking
the pole to zero. If $w_{n}$ tends to a finite boundary point, then
$|\psi(w_{n})|\to1$: otherwise a subsequence would remain in a compact
subset of $\D$, whose image under $\psi^{-1}$ is compact inside
$U$. The Green formula then gives the claimed vanishing. We shall
also use the Green-function stopping identity on bounded subdomains;
in particular, the difference between the Green functions of a domain
and a subdomain, with the same pole, extends harmonically across that
pole. Our first lemma provides an estimate on the growth of $G_{U}(0,\cdot)$.
\begin{lem}
$\dagger$ \label{lem:greenbound} For every $f\in\Sc$ and $U=f(\D)$,
\begin{equation}
0\le G_{U}(0,w)\le\frac{1}{\pi\sqrt{|w|}},\qquad w\in U\setminus\{0\}.\label{eq:universalgreen}
\end{equation}
More precisely, 
\begin{equation}
\limsup_{\substack{w\in U\\
|w|\to\infty
}
}\pi\sqrt{|w|}G_{U}(0,w)\le\sqrt{\alpha(f)}.\label{eq:refinedgreen}
\end{equation}
If $\alpha(f)=0$, the resulting little-$o$ estimate is uniform outside
large disks. 
\end{lem}

\begin{rem}
A sharp estimate can be obtained. More precisely, we have 
\[
G_{U}(0,w)\le\frac{2}{\pi}\text{arsinh}\left(\frac{1}{2\sqrt{|w|}}\right).
\]
Indeed, putting $r=|f^{-1}(w)|$, the growth theorem gives
\[
\frac{1-r}{2\sqrt{r}}\leq\frac{1}{2\sqrt{|w|}}.
\]
Observe that
\[
\sinh\left(-\frac{1}{2}\log r\right)=\frac{1-r}{2\sqrt{r}}.
\]
Applying the increasing function $\operatorname{arsinh}$ establishes
the inequality. Equality holds for the Koebe function along the positive
real axis, since
\[
k(r)=\frac{r}{(1-r)^{2}}.
\]
\end{rem}

Now we need to find a sharp upper bound of the survival probability
$S_{V}(t)$. To do so, we use a truncation approach of $V$ with $B_{R}=B(0,R)$.
Intersections with $B_{R}$ are understood through the component containing
the starting point whenever necessary. Set 
\[
\sigma_{R}:=T_{V}\wedge T_{B_{R}}.
\]
In particular, $\sigma_{R}\longrightarrow T_{V}$ as $R$ gets large.
Splitting according to whether the event $\left\{ \sigma_{R}>t\right\} $
occurs, we obtain for every $t>0$,
\begin{equation}
0\le\mathbf{P}_{0}(\sigma_{R}>t)\le S_{V}(t)\le\mathbf{P}_{0}(T_{B_{R}}<T_{V})+\mathbf{P}_{0}(\sigma_{R}>t).\label{eq:truncgeneral}
\end{equation}
In order to get an upper bound for $S_{V}(t)$, we need to investigate
the behavior of the R.H.S of \eqref{eq:truncgeneral}. The next lemma
address this matter. 
\begin{lem}
$\dagger$ \label{lem:occupation} Let $V$ be a Schlicht domain.
Then

\begin{align}
\mathbf{E}_{0}(\sigma_{R}) & \le\frac{4}{3}R^{3/2},\label{eq:occupation}\\
\mathbf{P}_{0}(T_{B_{R}}<T_{V}) & \le\frac{2\mathbf{E}_{0}(\sigma_{R})}{R^{2}}.\label{eq:circleescape}\\
S_{V}(R^{2}) & \le\frac{4}{\sqrt{R}}.\label{eq:survbound}
\end{align}
In particular
\begin{equation}
S_{V}(t)\le\min\{1,4t^{-1/4}\},\qquad t>0.\label{eq:weakbound}
\end{equation}
\end{lem}

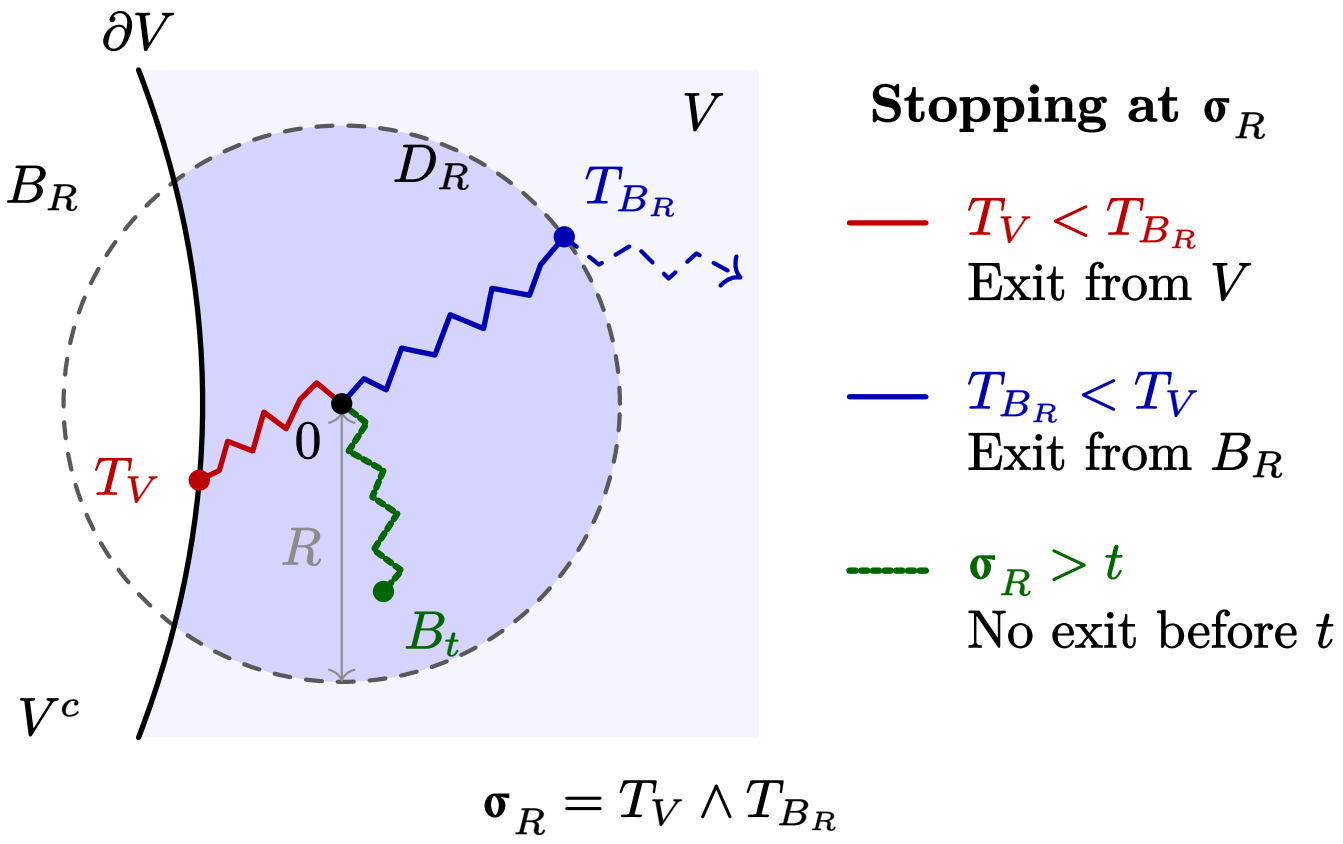
\begin{figure}[H]
\centering \begin{tikzpicture}[
  x=0.92cm,y=0.92cm,font=\small,
  line cap=round,line join=round
]
  \def\truncationboundary{
    (-1.4608,-2.4)
    .. controls (-0.8464,-0.8) and (-0.8464,0.8)
    .. (-1.4608,2.4)
  }

  \fill[blue!4] \truncationboundary
    -- (3,2.4) -- (3,-2.4) -- cycle;
  \begin{scope}
    \clip (0,0) circle (2);
    \fill[blue!17] \truncationboundary
      -- (3,2.4) -- (3,-2.4) -- cycle;
  \end{scope}

  \draw[black!65,dashed,line width=0.8pt]
    (0,0) circle (2);
  \draw[black,line width=1pt] \truncationboundary;

  \node[above] at (-1.4608,2.4) {$\partial V$};
  \node at (-2.15,1.55) {$B_R$};
  \node at (2.6,2.1) {$V$};
  \node at (-2.1,-2.25) {$V^c$};
  \node at (0.65,1.7) {$D_R$};

  \draw[black!45,<->] (0,-0.05) -- (0,-2)
    node[midway,left] {$R$};

  \draw[red!75!black,line width=1pt]
    (0,0) -- (-0.18,0.15) -- (-0.3,0.03)
    -- (-0.4,-0.18) -- (-0.56,-0.06)
    -- (-0.64,-0.34) -- (-0.82,-0.27)
    -- (-0.88,-0.48) -- (-1.0242,-0.55);
  \fill[red!75!black] (-1.0242,-0.55) circle (2pt);
  \node[anchor=east,text=red!75!black]
    at (-1.1442,-0.55) {$T_V$};

  \draw[blue!70!black,line width=1pt]
    (0,0) -- (0.16,0.18) -- (0.32,0.1)
    -- (0.43,0.4) -- (0.67,0.35)
    -- (0.78,0.64) -- (1.02,0.54)
    -- (1.08,0.83) -- (1.35,0.78)
    -- (1.43,1) -- (1.6,1.2);
  \fill[blue!70!black] (1.6,1.2) circle (2pt);
  \node[above right,text=blue!70!black]
    at (1.6,1.2) {$T_{B_R}$};

  \draw[blue!70!black,dashed,->,line width=0.8pt]
    (1.6,1.2) -- (1.85,1) -- (2.1,1.15)
    -- (2.35,0.9) -- (2.55,1.08) -- (2.88,0.9);

  \draw[green!40!black,densely dotted,line width=1.2pt]
    (0,0) -- (0.18,-0.14) -- (0.05,-0.34)
    -- (0.3,-0.48) -- (0.22,-0.67)
    -- (0.4,-0.79) -- (0.23,-1.05)
    -- (0.43,-1.2) -- (0.3,-1.35);
  \fill[green!40!black] (0.3,-1.35) circle (2pt);
  \node[below right,text=green!40!black]
    at (0.3,-1.35) {$B_t$};

  \fill[black] (0,0) circle (2pt);
  \node[below left] at (0,0) {$0$};

  \node[anchor=west,font=\small\bfseries]
    at (3.65,2.1) {Stopping at $\sigma_R$};

  \draw[red!75!black,line width=1pt]
    (3.65,1.3) -- (4.2,1.3);
  \node[anchor=west,text=red!75!black]
    at (4.35,1.3) {$T_V<T_{B_R}$};
  \node[anchor=west]
    at (4.35,0.88) {Exit from $V$};

  \draw[blue!70!black,line width=1pt]
    (3.65,0.05) -- (4.2,0.05);
  \node[anchor=west,text=blue!70!black]
    at (4.35,0.05) {$T_{B_R}<T_V$};
  \node[anchor=west]
    at (4.35,-0.37) {Exit from $B_R$};

  \draw[green!40!black,densely dotted,line width=1.2pt]
    (3.65,-1.2) -- (4.2,-1.2);
  \node[anchor=west,text=green!40!black]
    at (4.35,-1.2) {$\sigma_R>t$};
  \node[anchor=west]
    at (4.35,-1.62) {No exit before $t$};

  \node at (2.3,-2.9)
    {$\sigma_R=T_V\wedge T_{B_R}$};
\end{tikzpicture} \caption{Truncation by the disc $B_{R}$. The shaded region $D_{R}$ is the
component of $V\cap B_{R}$ containing zero; a curved boundary is
used for illustration. The red path exits $V$ first, while the blue
path reaches the circle first. Its dashed continuation remains in
$V$, although the truncated process has already stopped. The green
path stays in $D_{R}$ up to time $t$. All paths are schematic.}
\label{fig:domain-truncation} 
\end{figure}

The estimate \eqref{eq:weakbound} in  \Cref{lem:occupation} encodes
the minimum speed of decay of the survival probability $S_{V}(t)$
as $t\longrightarrow\infty$. Such a decay can not be slower than
$t^{-1/4}$ in the long run. For example, one can not find a Schlicht
domain $V$ for which $S_{V}(t)\sim1/\ln(t)$ as $t\longrightarrow\infty$.
Brassesco \cite[Corollary, equation~(2.19), p.~1502]{Brassesco92}
considers angular exit from a wedge of opening $\beta$, with initial
radius $\rho$ and initial angle $\beta/2$. With the same generator
$\tfrac{1}{2}\Delta$, her formula is 
\begin{equation}
\mathbf{P}_{\rho e^{\beta i/2}}(T_{\beta}>t)=\frac{4e^{-\rho^{2}/(4t)}}{\sqrt{\pi}\,\Gamma\bigl(\pi/(2\beta)+1/2\bigr)}\left(\frac{\rho^{2}}{8t}\right)^{\pi/(2\beta)}+o\bigl(t^{-\pi/(2\beta)}\bigr).\label{eq:Brassesco's asym}
\end{equation}
The slit plane corresponds to $\beta=2\pi$, with its two banks as
the absorbing angular boundaries. Translating the tip of $\mathcal{K}$
to zero gives initial radius $\rho=1/4$ on the bisector. Hence 
\begin{equation}
S_{\mathcal{K}}(t)\sim\frac{4}{\sqrt{\pi}\,\Gamma(3/4)}(128t)^{-1/4}=\kappa t^{-1/4}.\label{eq:koebe tail}
\end{equation}
In particular, the long run decay of order $t^{-1/4}$ is attained
by the Koebe domain. No attempt has been made to optimize the numerical
constants in the preceding estimates. The exponent $1/4$, however,
is optimal, as demonstrated by the Koebe domain.

\section{Functions of zero Hayman index  }\label{sec:zero}

The estimates established in \Cref{sec:prelim} imply our main \Cref{thm:main}
when $\alpha(f)=0$. \Cref{lem:greenbound} gives
\[
G_{U}(0,w)=o(|w|^{-1/2})\qquad(|w|\to\infty),
\]
uniformly as $w$ ranges over $U$ outside large disks. By the occupation-time
estimate established in the proof of \Cref{lem:occupation},
\begin{equation}
\mathbf{E}_{0}(\sigma_{R})\leq\int_{U\cap B_{R}}G_{U}(0,w)\dd A(w)=o(R^{3/2}).\label{eq:zerooccupation}
\end{equation}
Consequently,
\[
S_{U}(R^{2})\leq\frac{3\mathbf{E}_{0}(\sigma_{R})}{R^{2}}=o(R^{-1/2}),\qquad R\to\infty.
\]
Equivalently,

\[
S_{U}(t)=o(t^{-1/4}),\qquad t\to\infty.
\]
This is \eqref{eq:mainlimit} with zero right-hand side. Notice that
no moment strictly above $1/4$ has been assumed. If $U$ is bounded,
then using the spectral expansion of the heat flow shows that the
long run decay is of exponential rate, which is faster than $t^{-1/4}$.
This is consistent with the fact that any bounded Schlicht domain
$U$ has zero Hayman index. Although the converse is not necessary
as shows the example of a half plane. 
\begin{example}[A parabolic domain with zero Hayman index]
 Define 
\[
f_{\mathrm{par}}(z)=\left(\operatorname{arctanh}\sqrt{z}\right)^{2}=\frac{1}{4}\left(\log\frac{1+\sqrt{z}}{1-\sqrt{z}}\right)^{2}.
\]
Although this expression involves a square root, it can be shown it
defines a single-valued analytic function on $\mathbb{D}$. In particular
\[
U_{\mathrm{par}}=f_{\mathrm{par}}(\mathbb{D})=\left\{ X+iY:X>\frac{4Y^{2}}{\pi^{2}}-\frac{\pi^{2}}{16}\right\} .
\]
The Taylor coefficients of $f_{\mathrm{par}}$ are nonnegative. Consequently,
for $0<r<1$, 
\[
M(r,f_{\mathrm{par}})=f_{\mathrm{par}}(r)=\frac{1}{4}\left(\log\frac{1+\sqrt{r}}{1-\sqrt{r}}\right)^{2}\sim\frac{1}{4}\left(\log\frac{4}{1-r}\right)^{2},\,\,\,\,r\rightarrow1.
\]
Hence
\[
\alpha(f_{\mathrm{par}})=\lim_{r\uparrow1}(1-r)^{2}M(r,f_{\mathrm{par}})=0.
\]
This example illustrates the fact that an unbounded Schlicht domain
can have zero Hayman index even when its conformal map has only logarithmic
squared growth. 
\end{example}

\begin{rem}
For this domain $U_{\mathrm{par}}$, the results of Bañuelos--DeBlassie--Smits
\cite{BDS01}, together with translation, rotation and Brownian scaling,
give constants $c_{1},c_{2}>0$ such that, for all sufficiently large
$t$, 
\[
e^{-c_{2}t^{1/3}}\le\mathbf{P}_{0}(T_{U_{\mathrm{par}}}>t)\le e^{-c_{1}t^{1/3}}.
\]
This is consistent with our main theorem. The survival probability
decays faster than every negative power of $t$, while every positive
exit-time moment is finite. This illustrates the variety of decay
rates contained in the zero-Hayman-index case. Although the origin
is the focus of the parabola, a starting point excluded for simplicity
in \cite{BDS01}, the same estimates also follow directly by coupling
Brownian motions started at $-\delta$, $0$ and $\delta$, where
$0<\delta<\pi^{2}/16$, and observing that
\[
S_{U_{\mathrm{par}}}(t,-\delta)\leq S_{U_{\mathrm{par}}}(t,0)\leq S_{U_{\mathrm{par}}}(t,\delta).
\]
\end{rem}

\begin{figure}[H]
\centering \begin{tikzpicture}[scale=1.3]

\fill[blue!10] (0,0) circle (1);
\draw[blue!70!black,thick] (0,0) circle (1);

\draw[->,gray] (-1.4,0) -- (1.4,0);
\draw[->,gray] (0,-1.4) -- (0,1.4);

\fill[red!75!black] (0,0) circle (2pt);
\node[below left] at (0,0) {$0$};

\fill[blue!70!black] (1,0) circle (1.5pt);
\node[below right] at (1,0) {$1$};
\node[below left] at (-1,0) {$-1$};

\draw[->,very thick,teal!75!black]
    (0.22,0) -- (0.88,0);
\node[above,teal!75!black] at (0.57,0.08)
    {$r\uparrow1$};

\node at (0,1.85) {$\mathbb D$};

\draw[->,thick] (1.65,0.55) -- (4.55,0.55);

\node at (3.1,1.05)
    {$f_{\mathrm{par}}(z)
      =\bigl(\operatorname{arctanh}\sqrt z\bigr)^2$};

\node[align=center] at (3.1,-0.15)
    {conformal\\map};

\begin{scope}[shift={(6.2,0)}]

\fill[blue!10]
    (1.5271,-2.3)
    .. controls (-1.3315,-0.7667)
             and (-1.3315,0.7667) ..
    (1.5271,2.3)
    -- (3.3,2.3)
    -- (3.3,-2.3)
    -- cycle;

\draw[->,gray] (-1.25,0) -- (3.55,0)
    node[right] {$X$};
\draw[->,gray] (0,-2.55) -- (0,2.6)
    node[above] {$Y$};

\draw[blue!70!black,very thick]
    (1.5271,-2.3)
    .. controls (-1.3315,-0.7667)
             and (-1.3315,0.7667) ..
    (1.5271,2.3);

\fill[red!75!black] (0,0) circle (2pt);
\node[below right] at (0,0) {$f_{\mathrm{par}}(0)=0$};

\fill[blue!70!black] (-0.6169,0) circle (1.8pt);
\node[above left] at (-0.6169,0)
    {$-\dfrac{\pi^2}{16}$};

\draw[->,very thick,teal!75!black]
    (0.25,0) -- (3.15,0);
\node[above,teal!75!black] at (1.75,0.08)
    {$f_{\mathrm{par}}(r)\longrightarrow+\infty$};

\node[align=center] at (1.8,1.55)
    {$U_{\mathrm{par}}$\\[3pt]
     $\displaystyle
       X>\frac{4Y^2}{\pi^2}-\frac{\pi^2}{16}$};

\end{scope}

\node[align=center] at (4.1,-3.15)
    {$\displaystyle
      M(r,f_{\mathrm{par}})
      \sim \frac14
      \left(\log\frac{4}{1-r}\right)^2
      \qquad\Longrightarrow\qquad
      \alpha(f_{\mathrm{par}})=0.$};

\end{tikzpicture} \caption{The normalized conformal map from the unit disc onto a parabolic domain.
As $r\uparrow1$, its image tends to infinity, but its logarithmic
squared growth gives zero Hayman index.}
\label{fig:parabolic-map} 
\end{figure}

\section{Scaling at a direction of maximal growth: A universal scaling lemma}

\label{sec:scaling} In this section, assume $\alpha=\alpha(f)>0$.
Let $\xi_{0}=e^{\theta_{0}i}$ be the direction of maximal growth
of $f$. Replacing $f(z)$ by $\overline{\xi_{0}}f(\xi_{0}z)$ rotates
its image and preserves its normalization, its index, and its exit-time
law. We may therefore suppose $\theta_{0}=0$. Set 
\begin{equation}
a_{\varepsilon}=f(1-\varepsilon),\qquad\Omega_{\varepsilon}=a^{-1}_{\varepsilon}U.\label{eq:scales}
\end{equation}
Division by the complex number $a_{\varepsilon}$ includes a rotation.
No convergence of its argument will be needed.

The choice of scaling is guided jointly by conformal growth and Brownian
scaling. Along the direction of maximal growth, which we have arranged
to be $1$, Hayman's regularity theorem gives 
\[
|a_{\varepsilon}|=|f(1-\varepsilon)|\sim\alpha(f)\varepsilon^{-2}.
\]
Dividing by the actual complex value $a_{\varepsilon}$ both rescales
the domain and aligns the distinguished point $f(1-\varepsilon)$
with $1$. Brownian scaling and rotational invariance then give 
\begin{equation}
S_{U}(|a_{\varepsilon}|^{2})=S_{\Omega_{\varepsilon}}(1).\label{reformulation identity}
\end{equation}
Thus a large-time problem in a fixed domain becomes a fixed-time problem
in a varying domain.

The reformulation \eqref{reformulation identity} makes the problem
more accessible to conformal methods. The normalized maps allow us
to identify the limiting geometry, while bounded truncations provide
compact Green operators from which we can control the corresponding
heat semigroups at a fixed positive time. Moreover, truncating $\Omega_{\varepsilon}$
at radius $\eta$ corresponds to truncating the original domain at
radius $\eta|a_{\varepsilon}|$. The truncation therefore follows
the natural Brownian scale, rather than remaining fixed as time increases.
Uniform truncation estimates will allow us to recover the full-domain
behavior after taking the scaling limit.

The following lemma identifies the universal conformal profile $z^{-2}$
and, consequently, the slit plane 
\[
S=\mathbb{C}\setminus(-\infty,0]
\]
as the limiting geometry for every positive-index map. 

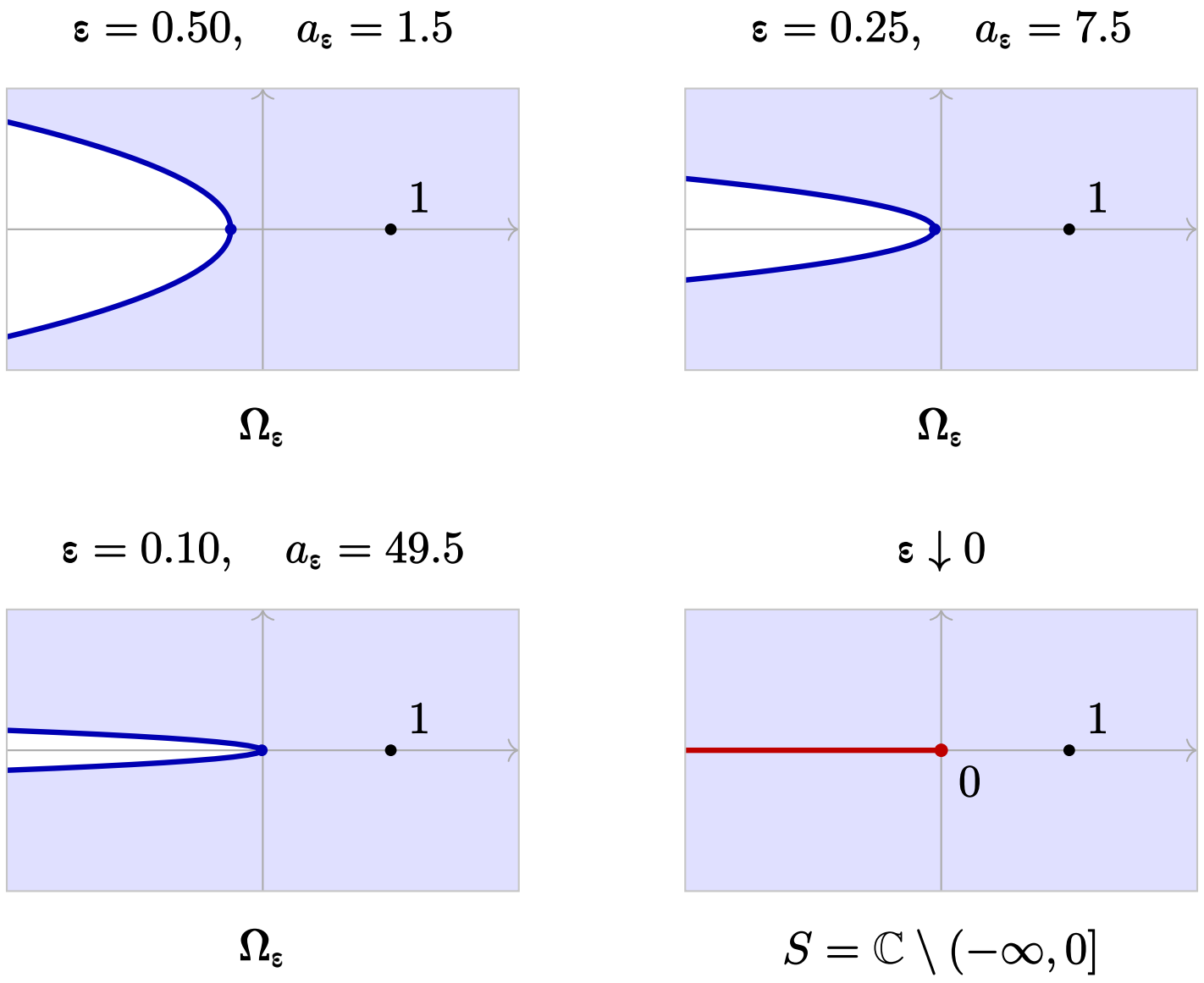
\begin{figure}[H]
\centering
\begin{tikzpicture}[
    x=1cm,y=1.1cm,
    domainfill/.style={fill=blue!12},
    boundary/.style={blue!70!black,very thick},
    axis/.style={gray!65,thin,->},
    slit/.style={red!75!black,very thick},
    every node/.style={font=\small}
]


\foreach \eps/\sx/\sy in {
    0.50/0/0,
    0.25/5.3/0,
    0.10/0/-3.7
}{
  \begin{scope}[shift={(\sx,\sy)}]
    \pgfmathsetmacro{\aval}{(1/(\eps*\eps)-1)/2}
    \pgfmathsetmacro{\tip}{-3/(8*\aval)}

    \begin{scope}
      \clip (-2,-1) rectangle (2,1);

      \fill[domainfill]
        plot[domain=-1:1,samples=150,variable=\t]
          ({\tip-2*\aval*\t*\t},{\t})
        -- (2,1) -- (2,-1) -- cycle;

      \draw[axis] (-2,0) -- (2,0);
      \draw[axis] (0,-1) -- (0,1);

      \draw[boundary]
        plot[domain=-1:1,samples=150,variable=\t]
          ({\tip-2*\aval*\t*\t},{\t});

      \fill[blue!70!black] (\tip,0) circle (1.3pt);
      \fill (1,0) circle (1.3pt);
      \node[above right] at (1,0) {$1$};
    \end{scope}

    \draw[gray!45] (-2,-1) rectangle (2,1);
    \node[above] at (0,1.15)
      {$\varepsilon=\eps,\quad
        a_\varepsilon=
        \pgfmathprintnumber[fixed,precision=1]{\aval}$};
    \node[below] at (0,-1.15)
      {$\Omega_\varepsilon$};
  \end{scope}
}

\begin{scope}[shift={(5.3,-3.7)}]
  \fill[domainfill] (-2,-1) rectangle (2,1);
  \draw[axis] (-2,0) -- (2,0);
  \draw[axis] (0,-1) -- (0,1);

  \draw[slit] (-2,0) -- (0,0);
  \fill[red!75!black] (0,0) circle (1.5pt);
  \node[below right] at (0,0) {$0$};

  \fill (1,0) circle (1.3pt);
  \node[above right] at (1,0) {$1$};

  \draw[gray!45] (-2,-1) rectangle (2,1);
  \node[above] at (0,1.15) {$\varepsilon\downarrow0$};
  \node[below] at (0,-1.15)
    {$S=\mathbb C\setminus(-\infty,0]$};
\end{scope}

\end{tikzpicture} \caption{Rescaled domains for $f(z)=\tfrac{1}{2}((1-z)^{-2}-1)$, where $a_{\varepsilon}=\tfrac{1}{2}(\varepsilon^{-2}-1)$.
The blue region is $\Omega_{\varepsilon}=\{X+iY:X>-3/(8a_{\varepsilon})-2a_{\varepsilon}Y^{2}\}$.
As $\varepsilon\downarrow0$, the excluded region narrows toward the
negative real ray, yielding the slit-plane kernel limit. The red ray
in the final panel is excluded.}
\label{fig:parabolic-slit-limit} 
\end{figure}

What do Schlicht domains of positive Hayman index have in common at
large scales? The following lemma, which lies at the heart of our
approach, reveals a remarkable universality. However different their
geometries may be, all such domains share the same limiting conformal
profile when rescaled along their respective directions of maximal
growth. This common feature provides the geometric foundation for
the universality of their long-time Brownian survival asymptotics.
\begin{lem}[Universal scaling]
 \label{lem:localscaling} As $\varepsilon\downarrow0$, 
\begin{equation}
F_{\varepsilon}(z):=\frac{f(1-\varepsilon z)}{a_{\varepsilon}}\longrightarrow z^{-2}\label{eq:localscaling}
\end{equation}
locally uniformly on the right half-plane $\mathbb{H}=\{z:\Ree z>0\}$. 
\end{lem}

\begin{proof}
The domain of $F_{\varepsilon}$ is the open disc 
\[
\mathbb{H}_{\varepsilon}=\{z:|1-\varepsilon z|<1\},
\]
which eventually contains every compact subset of $\mathbb{H}$ by
shrinking $\varepsilon$. For $z$ in such a compact set, 
\[
1-|1-\varepsilon z|=\varepsilon\Ree z+O(\varepsilon^{2}),
\]
uniformly. The definition of the Hayman index and \eqref{eq:scales}
show that the family is locally bounded and that each subsequential
limit $F$ satisfies 
\begin{equation}
|F(z)|\le(\Ree z)^{-2},\qquad|F(x)|=x^{-2}\ (x>0),\qquad F(1)=1.\label{eq:limitconstraints}
\end{equation}
To identify $F$, consider the auxiliary function
\[
u(x,y)=\log|F(x+iy)|+2\log x,
\]
which is well defined in a neighborhood of the positive real axis,
since $|F(x)|=x^{-2}>0$. The preceding estimates yield
\[
u(x,y)\leq0,\qquad u(x,0)=0.
\]
Consequently, $\nabla u(x,0)=0$ for every $x>0$. The Cauchy-Riemann
equations therefore give
\[
\frac{F'(x)}{F(x)}=-\frac{2}{x},\qquad x>0.
\]
Equivalently, $(z^{2}F(z))'$ vanishes along the positive real axis
and hence, by the identity theorem, throughout $\mathbb{H}$. Since
$F(1)=1$, we conclude that
\[
F(z)=z^{-2}.
\]
The uniqueness of the subsequential limit completes the proof.
\end{proof}

Recognizing this common limit led us to the Koebe domain as the natural
comparison model: the slit plane is precisely a translate of $\mathcal{K}$.
Brassesco's known slit-plane asymptotic \cite{Brassesco92} then provides
the explicit model behavior that we seek to transfer to $U$. There
is, however, a difficulty that geometric convergence alone does not
resolve. The starting point $0$ remains interior to each $\Omega_{\varepsilon}$,
but becomes the boundary tip of the limiting slit. The unnormalized
survival probabilities therefore tend to zero, and their convergence
does not determine the leading coefficient. Controlling this degeneration
through normalized Green functions, and transferring that control
to survival probabilities, is the essential bridge between the conformal
scaling limit and the long-time asymptotic. 

\Cref{lem:localscaling}, the universal scaling lemma, is connected
with Bazilevich's estimates for $\log(f/\mathscr{k})$ when the Hayman
index is positive, as recalled in \cite{Girela99}. The estimates
therein can provide an alternative route to the scaling limit. Our
approach is a direct normal-family proof and identify the universal
profile $z^{-2}$ that underlies the subsequent convergence of domains
and normalized Green functions. Put 
\begin{equation}
S=\C\setminus(-\infty,0],\qquad h(z)=\frac{1}{\pi}\Ree(z^{-1/2}),\quad z\in S,\label{eq:slit}
\end{equation}
where the square root is the branch with positive real part. In particular,
$h$ is a positive harmonic function on $S$ which vanishes continuously
on both banks of the slit away from its tip. At the origin, it exhibits
a boundary singularity of order $|z|^{-1/2}$.

$S$ is the whole plane minus the slit $(-\infty,0]$. The domains
$\mathbb{H}_{\varepsilon}$ increase to the right half-plane $\mathbb{H}$,
and $F_{\varepsilon}$ maps $\mathbb{H}_{\varepsilon}$ conformally
onto $\Omega_{\varepsilon}$. Since $F_{\varepsilon}$ converges locally
uniformly on $\mathbb{H}$ to $z^{-2}$, whose image is the slit plane
$S$, one expects $\Omega_{\varepsilon}$ to converge to $S$. The
Carathéodory kernel theorem makes this precise; the convergence of
inverse maps then yields the normalized Green-function limit below.
\begin{prop}
$\dagger$ \label{prop:scaledgreen} The domains $\Omega_{\varepsilon}$
converge to $S$ in the Carathéodory sense based at $1$. Moreover,
\begin{equation}
g_{\varepsilon}(z):=\varepsilon^{-1}G_{\Omega_{\varepsilon}}(0,z)\longrightarrow h(z)\label{eq:scaledgreen}
\end{equation}
locally uniformly on $S$, and, for all sufficiently small $\varepsilon$,
\begin{equation}
0\le g_{\varepsilon}(z)\le C_{\alpha}|z|^{-1/2}.\label{eq:scaledbound}
\end{equation}
\end{prop}

Each Green function $G_{\Omega_{\varepsilon}}(0,\cdot)$ is harmonic
away from its interior pole at zero. As the domains converge, this
fixed pole becomes the tip of the boundary slit of the limiting domain
$S$. The Green functions themselves tend to zero locally on $S$,
but in what scale? The Division by $\varepsilon$ reveals a nontrivial
harmonic limit with a boundary singularity at the slit tip. Moreover,
we established a control on this transition from an interior pole
to a boundary singularity.

Proposition \ref{prop:scaledgreen} reveals the following geometric
fact: For every Schlicht function with positive Hayman index, the
normalized domains $\Omega_{\varepsilon}=U/f(1-\varepsilon)$, after
rotating the direction of maximal growth to $1$, converge to the
same slit plane $S$ in the Carathéodory kernel sense based at $1$.
Thus $S$ can be viewed as a universal limiting domain for this normalization.

\begin{figure}[H]
\centering
\resizebox{0.85\linewidth}{!}{%
\begin{tikzpicture}[
    x=1cm,y=1cm,
    font=\small,
    axis/.style={
        -{Stealth[length=1.5mm]},
        black!35,line width=.4pt
    },
    mapping/.style={
        -{Stealth[length=2.8mm]},
        scaleviolet,line width=1pt
    },
    limiting/.style={
        -{Stealth[length=2.5mm]},
        scaleviolet,line width=.8pt
    },
    point/.style={
        circle,fill=black,inner sep=1.5pt
    },
    window/.style={
        draw=black!20,line width=.4pt
    }
]


\node[font=\bfseries,text=scaleblue]
  at (2,2.45) {Expanding source disks};

\node[font=\bfseries,text=scaleorange]
  at (9,2.45) {Rescaled image domains};

\node at (2,2.02)
  {$\varepsilon_1>\varepsilon_2>\varepsilon_3>0$};

\node at (9,2.02)
  {$\Omega_\varepsilon=a_\varepsilon^{-1}U$};

\begin{scope}
  \clip (-.45,-1.7) rectangle (4.45,1.7);

  \fill[scaleviolet!7]
    (3,0) circle[radius=3];
  \fill[scaleblue!11]
    (1.8,0) circle[radius=1.8];
  \fill[scaleteal!20]
    (1.1,0) circle[radius=1.1];

  \draw[scaleteal,densely dotted,line width=1pt]
    (1.1,0) circle[radius=1.1];
  \draw[scaleblue,dashed,line width=.9pt]
    (1.8,0) circle[radius=1.8];
  \draw[scaleviolet,line width=1pt]
    (3,0) circle[radius=3];

  \draw[axis] (-.3,0)--(4.3,0);
  \draw[axis] (0,-1.55)--(0,1.55);

  \node[text=scaleteal] at (1.15,-.7)
    {$\mathbb H_{\varepsilon_1}$};
  \node[text=scaleblue] at (2.75,-1.1)
    {$\mathbb H_{\varepsilon_2}$};
  \node[text=scaleviolet] at (3.75,1.1)
    {$\mathbb H_{\varepsilon_3}$};
\end{scope}

\draw[window] (-.45,-1.7) rectangle (4.45,1.7);
\draw[fill=white] (0,0) circle[radius=1.7pt];
\node[below left] at (0,-.04) {$0$};
\node[point,label=below:$1$] at (1,0) {};

\node[font=\footnotesize] at (2,-2.02)
  {$\mathbb H_\varepsilon
    =\{z:|1-\varepsilon z|<1\}$};

\begin{scope}[shift={(9,0)}]
  \fill[scaleorange!9]
    (-2.45,-1.7) rectangle (2.45,1.7);

  \fill[white]
    (-2.45,.64)
    .. controls (-1.55,.5) and (-.8,.4) .. (-.35,0)
    .. controls (-.8,-.4) and (-1.55,-.5) .. (-2.45,-.64)
    -- cycle;

  \draw[scaleorange,line width=1.1pt]
    (-2.45,.64)
    .. controls (-1.55,.5) and (-.8,.4) .. (-.35,0)
    .. controls (-.8,-.4) and (-1.55,-.5) .. (-2.45,-.64);

  \draw[axis] (-.2,0)--(2.3,0);
  \draw[axis] (0,-1.55)--(0,1.55);

  \node[text=scaleorange] at (-1.65,.9)
    {$\partial\Omega_\varepsilon$};
  \node[text=scaleorange] at (1.25,1.05)
    {$\Omega_\varepsilon$};

  \node[point,label=below left:$0$] at (0,0) {};
  \node[point,label=below:$1$] at (1,0) {};

  \draw[window]
    (-2.45,-1.7) rectangle (2.45,1.7);
\end{scope}

\node[font=\footnotesize\itshape,text=black!65]
  at (9,-2.02) {Finite-scale boundary shown schematically};

\draw[mapping] (4.7,.15)--(6.3,.15)
  node[midway,above=6pt] {$F_\varepsilon$};

\node[font=\footnotesize,text=scaleviolet]
  at (5.5,-.45) {$F_\varepsilon(1)=1$};

\node[text=scaleviolet] at (5.5,1.2)
  {$\displaystyle
    \frac{f(1-\varepsilon z)}{f(1-\varepsilon)}$};


\draw[limiting] (2,-2.38)--(2,-3.87);
\node[anchor=west,align=left,font=\footnotesize]
  at (2.2,-3.12)
  {$\varepsilon\downarrow0$\\increasing exhaustion};

\draw[limiting] (9,-2.38)--(9,-3.87);
\node[anchor=west,align=left,font=\footnotesize]
  at (9.2,-3.12)
  {$\varepsilon\downarrow0$\\
   Carath\'eodory convergence\\based at $1$};


\begin{scope}[shift={(0,-6)}]
  \fill[scaleblue!9]
    (0,-1.7) rectangle (4.45,1.7);

  \draw[scaleblue,line width=1.1pt]
    (0,-1.7)--(0,1.7);
  \draw[axis] (-.3,0)--(4.3,0);

  \node[text=scaleblue] at (2,1.05)
    {$\mathbb H=\{z:\operatorname{Re}z>0\}$};

  \draw[fill=white,draw=scaleblue]
    (0,0) circle[radius=1.7pt];
  \node[below left] at (0,-.04) {$0$};
  \node[point,label=below:$1$] at (1,0) {};

  \draw[window]
    (-.45,-1.7) rectangle (4.45,1.7);
\end{scope}

\begin{scope}[shift={(9,-6)}]
  \fill[scaleteal!9]
    (-2.45,-1.7) rectangle (2.45,1.7);

  \draw[axis] (0,0)--(2.3,0);
  \draw[axis] (0,-1.55)--(0,1.55);

  \draw[scaleorange,line width=2pt]
    (-2.45,0)--(0,0);
  \draw[fill=white,draw=scaleorange,line width=.9pt]
    (0,0) circle[radius=1.9pt];

  \node[below left] at (0,-.04) {$0$};
  \node[point,label=below:$1$] at (1,0) {};

  \node[text=scaleorange] at (-1.45,.32)
    {removed slit};
  \node[text=scaleteal] at (0,1.05)
    {$S=\mathbb C\setminus(-\infty,0]$};

  \draw[window]
    (-2.45,-1.7) rectangle (2.45,1.7);
\end{scope}

\draw[mapping] (4.7,-5.85)--(6.3,-5.85)
  node[midway,above=6pt] {$z\longmapsto z^{-2}$};

\node[font=\footnotesize,text=scaleviolet]
  at (5.5,-6.45) {conformal};

\end{tikzpicture}} \caption{Conformal scaling at a direction of maximal growth. The disks $\mathbb{H}_{\varepsilon}$
increase to $\mathbb{H}$, while $F_{\varepsilon}$ converges locally
uniformly to $z^{-2}$. The corresponding image domains converge to
the slit plane in the Carathéodory sense based at the fixed point
$1$. The finite-scale target boundary is schematic.}
\label{fig:conformal-scaling-slit} 
\end{figure}
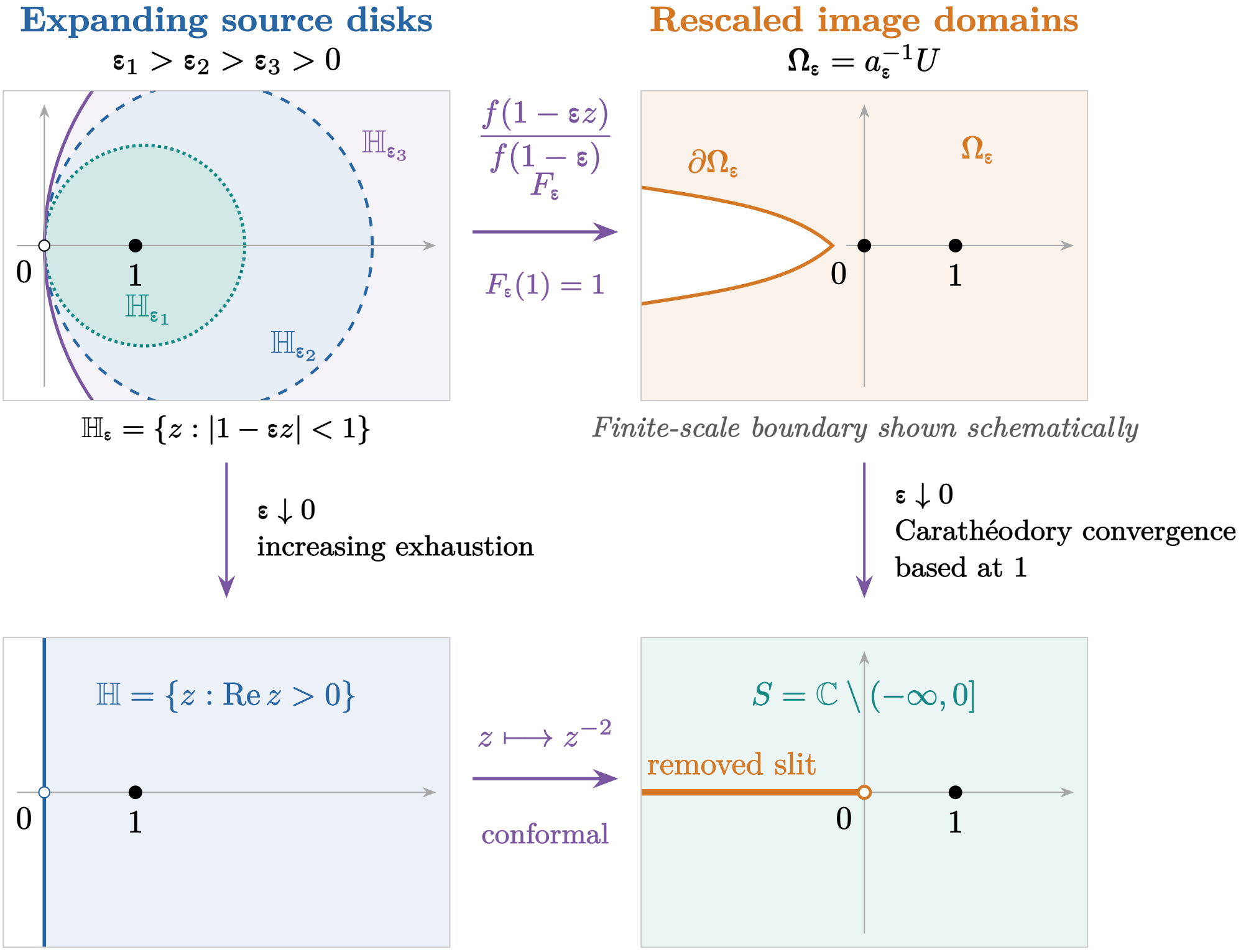

The slit plane $S$ is the universal limit of the rescaled domains
$\Omega_{\varepsilon}$, but the origin plays a different role in
the limit. It is the interior pole of $G_{\Omega_{\varepsilon}}(0,\cdot)$
for every $\varepsilon$, whereas in $S$ it is the tip of the slit
and hence a boundary point. This is why the Green functions require
separate analysis, which we conduct in the next section. 

\section{Bounded truncations and survival convergence}

\label{sec:truncations} The scaling limit results established in
\Cref{sec:scaling} describes the expected occupation of compact subsets
of the slit plane. To recover survival at a fixed time, we shall use
the integrated survival tail, , which is infinite even for the Koebe
domain. Indeed, the slit-plane asymptotic
\[
S_{K}(u,0)\sim\kappa u^{-1/4}
\]
 gives
\[
S_{K}(u,0)\ge(\kappa/2)u^{-1/4}
\]
 for all $u\ge u_{0}$, with $u_{0}$ sufficiently large. Hence, for
every $t>0$,
\[
\int_{K}G_{K}(0,z)\,S_{K}(t,z)\,dA(z)=\int^{\infty}_{t}S_{K}(u,0)\,du=\infty.
\]
Thus even in the model domain, the integrated tail is infinite at
every time, and its derivative cannot be used to recover $S_{K}(t,0)$.
Stopping Brownian motion at an outer circle makes the integrated tail
finite and allows us to carry out this argument before removing the
truncation. Classical truncated-cone kernels \cite{BanuelosSmits97}
and domain perturbation theory \cite{Daners03} provide background.
The crucial step here is to control the normalized Green functions
as their pole approaches the limiting boundary and transfer that information
to survival probabilities.\\
\\
\\

In this section, again $\alpha(f)$ is assumed positive. Fix $\eta>2$.
Let $D_{\varepsilon,\eta}$ denote the component of $\Omega_{\varepsilon}\cap B_{\eta}$
containing zero, and let $D_{\eta}=S\cap B_{\eta}$. These domains
are simply connected. Indeed, every Jordan curve in a component of
the intersection has its bounded interior contained in both of the
simply connected domains being intersected, and hence in that same
component. For small $\varepsilon$, the point $1$ belongs to $D_{\varepsilon,\eta}$.
To verify this detail, observe that the curve 
\[
s\in[0,1-\varepsilon]\longmapsto\frac{f(s)}{a_{\varepsilon}}
\]
joins zero to $1$, and 
\begin{equation}
\max_{0\le s\le1-\varepsilon}\frac{|f(s)|}{|a_{\varepsilon}|}\le\frac{M(1-\varepsilon,f)}{|a_{\varepsilon}|}\longrightarrow1.\label{eq:componentpath}
\end{equation}
Thus the whole curve lies in $B_{\eta}$ eventually. \Cref{prop:scaledgreen}
now implies that $D_{\varepsilon,\eta}$ converges to $D_{\eta}$
in the kernel sense based at $1$: every compact subset of $D_{\eta}$
can be joined to $1$ within a compact subset of $D_{\eta}$, and
hence lies in the indicated component eventually. Conversely, any
larger kernel would contradict the kernel limit $S$ or the fixed
disc constraint.

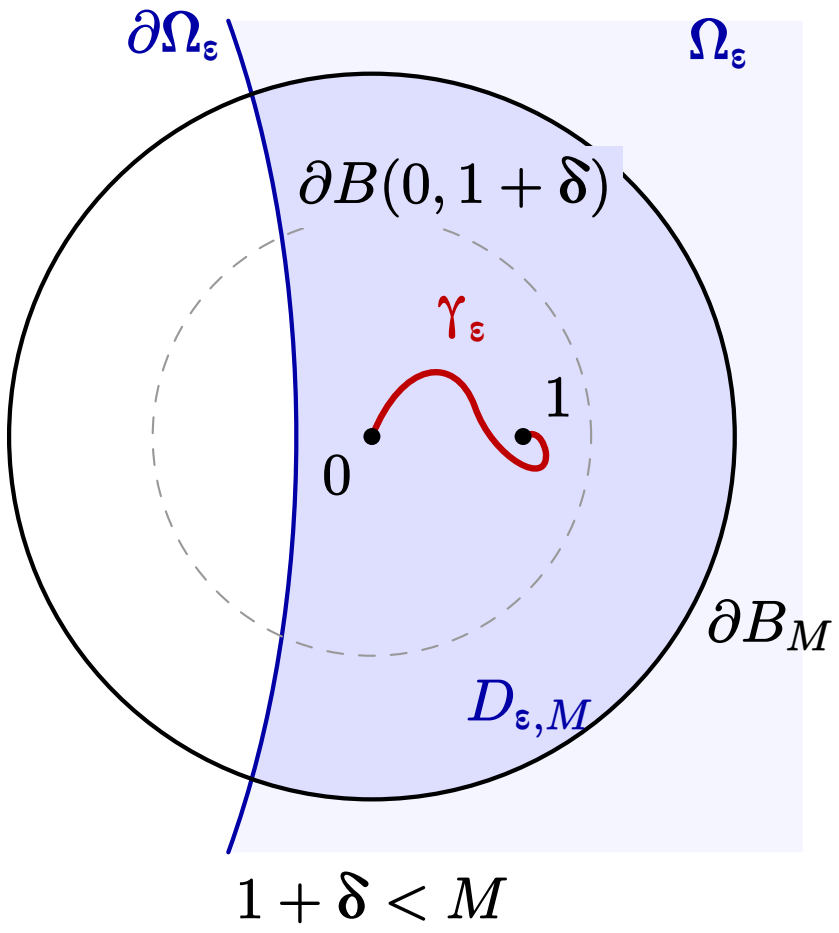
\begin{figure}[H]
\centering \begin{tikzpicture}[scale=1, line cap=round, line join=round]
  \fill[blue!4] (-0.95,-2.75)
    .. controls (-0.35,-1.1) and (-0.35,1.1) .. (-0.95,2.75)
    -- (2.85,2.75) -- (2.85,-2.75) -- cycle;

  \begin{scope}
    \clip (0,0) circle (2.4);
    \fill[blue!13] (-0.95,-2.75)
      .. controls (-0.35,-1.1) and (-0.35,1.1) .. (-0.95,2.75)
      -- (2.85,2.75) -- (2.85,-2.75) -- cycle;
  \end{scope}

  \draw[blue!65!black,thick] (-0.95,-2.75)
    .. controls (-0.35,-1.1) and (-0.35,1.1) .. (-0.95,2.75);
  \node[blue!65!black,anchor=east] at (-0.85,2.65)
    {$\partial\Omega_\varepsilon$};
  \node[blue!65!black] at (2.3,2.6)
    {$\Omega_\varepsilon$};

  \draw[thick] (0,0) circle (2.4);
  \node[anchor=west] at (2.08,-1.25)
    {$\partial B_M$};

  \draw[dashed,gray!80] (0,0) circle (1.45);
  \node[fill=blue!13,inner sep=2pt] at (0.55,1.65)
    {$\partial B(0,1+\delta)$};
  \node[blue!65!black] at (1.05,-1.8)
    {$D_{\varepsilon,M}$};

  \draw[red!75!black,very thick] (0,0)
    .. controls (0.2,0.5) and (0.55,0.55) .. (0.68,0.2)
    .. controls (0.8,-0.15) and (1.18,-0.35) .. (1.15,-0.1)
    .. controls (1.12,0.03) and (1.05,0.03) .. (1,0);
  \node[red!75!black] at (0.6,0.78)
    {$\gamma_\varepsilon$};

  \fill (0,0) circle (1.6pt) node[below left] {$0$};
  \fill (1,0) circle (1.6pt) node[above right] {$1$};
  \node at (0,-3.05) {$1+\delta<M$};
\end{tikzpicture}

\caption{Schematic illustration of the component argument. Fix $0<\delta<\eta-1$.
For sufficiently small $\varepsilon$, the curve $\gamma_{\varepsilon}(s)=f(s)/a_{\varepsilon}$,
$0\le s\le1-\varepsilon$, lies in $\Omega_{\varepsilon}\cap B(0,1+\delta)\subset\Omega_{\varepsilon}\cap B_{\eta}$.
It joins $0$ to $1$, so both points belong to $D_{\varepsilon,\eta}$.
The dashed disc need not be contained in $\Omega_{\varepsilon}$.}
\label{fig:component-path} 
\end{figure}

Truncation and scaling introduce two parameters into the survival
probability, the geometric cutoff $\eta$ and the scale $\varepsilon$.
To justify interchanging the limits $\eta\to\infty$ and $\varepsilon\downarrow0$,
we must control their joint effect in the difference $S_{\Omega_{\varepsilon}}(t)-S_{D_{\varepsilon,\eta}}(t)$. 
\begin{lem}[A uniform error]
 \label{lem:uniformtrunc} There is a constant $C_{\alpha}<\infty$
such that, for all sufficiently small $\varepsilon$, all $\eta>2$,
and all $t>0$, 
\begin{equation}
0\le S_{\Omega_{\varepsilon}}(t)-S_{D_{\varepsilon,\eta}}(t)\le C_{\alpha}\frac{\varepsilon}{\sqrt{\eta}}.\label{eq:uniformtrunc}
\end{equation}
In other words, $S_{\Omega_{\varepsilon}}(t)-S_{D_{\varepsilon,\eta}}(t)$
is $O\left(\frac{\varepsilon}{\sqrt{\eta}}\right)$ for small $\varepsilon$
and large $\eta$.
\end{lem}

\Cref{lem:uniformtrunc} follows by Brownian scaling and \Cref{lem:occupation}
applied to $U$ with $R=\eta|a_{\varepsilon}|$, we obtain
\[
0\le S_{\Omega_{\varepsilon}}(t)-S_{D_{\varepsilon,\eta}}(t)\leq\frac{8}{3\sqrt{\eta|a_{\varepsilon}|}}.
\]
The conclusion follows from $\varepsilon\sqrt{|a_{\varepsilon}|}\to\sqrt{\alpha}$.
\begin{lem}[$\dagger$ The normalized Green function with a pole approaching the
tip]
 \label{lem:truncatedgreen} Extend functions by zero to $B_{\eta}$
where necessary. Then 
\begin{equation}
v_{\varepsilon,\eta}(z):=\varepsilon^{-1}G_{D_{\varepsilon,\eta}}(0,z)\longrightarrow h_{\eta}(z):=\frac{1}{\pi}\Ree\left(z^{-1/2}-\frac{\sqrt{z}}{\eta}\right)\label{eq:truncatedgreen}
\end{equation}
locally uniformly on $D_{\eta}$ and in $L^{2}(B_{\eta})$. 
\end{lem}

\begin{rem}
One can interpret the term $\frac{\Ree(\sqrt{z})}{\pi\eta}$ is the
harmonic correction imposed by the outer circle of the truncation.
Indeed, it vanishes on both banks of the slit and agrees with 
\[
h(z)=\pi^{-1}\Ree(z^{-1/2})
\]
 on $|z|=\eta$. Subtracting it therefore enforces the zero boundary
condition on the outer circle while preserving the leading singularity
at the slit tip. For fixed $z\in S$, this correction tends to zero
as $\eta\to\infty$.
\end{rem}

For a bounded domain $V\subset B_{\eta}$, let $\mathcal{G}_{V}$
be its Green operator on $L^{2}(B_{\eta})$, with zero extension,
and let $P^{V}_{t}$ be its similarly extended killed semigroup. The
operators $\mathcal{G}_{V}$ are compact, nonnegative and self-adjoint.
On $L^{2}(V)$, $\mathcal{G}_{V}=A^{-1}_{V}$, where $A_{V}=-\tfrac{1}{2}\Delta_{V}$
is the Dirichlet Laplacian. We use this standard connection in the
normalization of \eqref{eq:green}; see \cite{Davies89,PortStone78}.

We are now at the last stage of building the ingredients of the proof
of \Cref{thm:main}. We pass from Green functions to Brownian survival
probabilities on the truncated domains. Convergence of the Green kernels
yields operator-norm convergence of the associated Green operators.
Continuous functional calculus then transfers this convergence to
the killed heat semigroups at each fixed positive time, giving the
following lemma.
\begin{lem}[$\dagger$ Convergence of killed semigroups]
 \label{lem:semigroups} For every $t>0$, 
\begin{equation}
\|P^{D_{\varepsilon,\eta}}_{t}-P^{D_{\eta}}_{t}\|_{L^{2}(B_{\eta})\to L^{2}(B_{\eta})}\longrightarrow0,\,\,\,\varepsilon\downarrow0.\label{eq:semigroupconv}
\end{equation}
In particular, $S_{D_{\varepsilon,\eta}}(t,\cdot)\to S_{D_{\eta}}(t,\cdot)$
in $L^{2}(B_{\eta})$. 
\end{lem}

When $\varepsilon$ shrinks to zero, the truncated survival probability
$S_{D_{\varepsilon,\eta}}(t)$ gets small as $0$ approaches the boundary
of $S$. The next result quantifies its rate of decay in $\varepsilon$.

Although the preceding lemma establishes convergence of the survival
functions in $L^{2}(B_{\eta})$, our interest lies in their values
at the origin. Pointwise evaluation is not continuous in $L^{2}$,
and the difficulty is compounded by the fact that the origin becomes
a boundary point of the limiting domain. To overcome this obstacle,
we first consider the integrated survival probability, which admits
a representation involving the normalized Green function. Monotonicity
will then allow us to recover the survival probability itself.
\begin{prop}[Integrated tails and a fixed positive time]
 \label{prop:boundedtails} For each $\eta>2$ and $t>0$, there
is a number $L_{\eta}(t)$, such that 
\begin{equation}
\varepsilon^{-1}S_{D_{\varepsilon,\eta}}(t)\longrightarrow L_{\eta}(t),\,\,\,\,\varepsilon\downarrow0.\label{eq:boundedtails}
\end{equation}
Moreover, the quantity $L_{\eta}(t)$ is independent of $f$.
\end{prop}

\begin{proof}
Define 
\[
H_{\varepsilon,\eta}(t)=\varepsilon^{-1}\mathbf{E}_{0}((T_{D_{\varepsilon,\eta}}-t)_{+})
\]
where $(\cdot)_{+}=\max(\cdot,0)$. The semigroup property and Tonelli's
theorem give the identity 
\begin{align}
H_{\varepsilon,\eta}(t) & =\int_{B_{\eta}}v_{\varepsilon,\eta}(z)S_{D_{\varepsilon,\eta}}(t,z)\dd A(z)\label{eq:integratedidentity}\\
 & \longrightarrow H_{\eta}(t):=\int_{D_{\eta}}h_{\eta}(z)S_{D_{\eta}}(t,z)\dd A(z).\label{eq:Hlimit}
\end{align}
For clarity, before division by $\varepsilon$ the integral on the
first line equals 
\[
\int^{\infty}_{0}\int p_{D_{\varepsilon,\eta}}(s,0,z)S_{D_{\varepsilon,\eta}}(t,z)\dd A(z)\dd s=\int^{\infty}_{t}S_{D_{\varepsilon,\eta}}(u)\dd u.
\]
Convergence in \eqref{eq:Hlimit} follows from \Cref{lem:truncatedgreen,lem:semigroups}
by the $L^{2}$ inner-product inequality.

The limit $H_{\eta}$ is differentiable for $t>0$. Indeed, $h_{\eta}\in L^{2}(D_{\eta})$
and 
\[
H_{\eta}(t)=\langle h_{\eta},e^{-tA_{D_{\eta}}}\mathbf{1}\rangle,\qquad\|A_{D_{\eta}}e^{-tA_{D_{\eta}}}\|\le\frac{1}{et}.
\]
Monotonicity of survival probabilities gives, for $0<b<t$, 
\begin{equation}
\frac{H_{\varepsilon,\eta}(t)-H_{\varepsilon,\eta}(t+b)}{b}\le\varepsilon^{-1}S_{D_{\varepsilon,\eta}}(t)\le\frac{H_{\varepsilon,\eta}(t-b)-H_{\varepsilon,\eta}(t)}{b}.\label{eq:secants}
\end{equation}
First let $\varepsilon\downarrow0$, using \eqref{eq:Hlimit}, and
then let $b\downarrow0$. Both bounds tend to $-H_{\eta}'(t)$. Thus
\eqref{eq:boundedtails} holds with $L_{\eta}(t)=-H_{\eta}'(t)$.
The formulas for $h_{\eta}$ and $D_{\eta}$ contain no dependence
on $f$, proving the stated universality. 
\end{proof}

\section{Proof of the main theorem (\Cref{thm:main}) }\label{sec:mainproof}

The case $\alpha(f)=0$ was treated in \Cref{sec:zero}. Suppose $\alpha(f)>0$
and keep using the notation of \eqref{eq:scales}. Apply the same
construction to the Koebe function, writing 
\[
b_{\varepsilon}=\mathscr{k}(1-\varepsilon)=\frac{1-\varepsilon}{\varepsilon^{2}},\qquad\widehat{\Omega}_{\varepsilon}=b^{-1}_{\varepsilon}\mathcal{K}=\mathbb{C}\setminus(-\infty,-{\textstyle \frac{\varepsilon^{2}}{4(1-\varepsilon)}}],
\]
and let $\widehat{D}_{\varepsilon,\eta}$ be the component of $\widehat{\Omega}_{\varepsilon}\cap B_{\eta}$
containing zero. \Cref{prop:boundedtails}, with $t=1$, gives 
\[
\varepsilon^{-1}\bigl(S_{D_{\varepsilon,\eta}}(1)-S_{\widehat{D}_{\varepsilon,\eta}}(1)\bigr)\longrightarrow0
\]
for every fixed $\eta>2$. \Cref{lem:uniformtrunc}, applied to both
families, consequently implies 
\[
\limsup_{\varepsilon\downarrow0}\varepsilon^{-1}|S_{\Omega_{\varepsilon}}(1)-S_{\widehat{\Omega}_{\varepsilon}}(1)|\le C_{\alpha}\eta^{-1/2}.
\]
Letting $\eta\to\infty$ proves 
\begin{equation}
S_{U}(|a_{\varepsilon}|^{2})-S_{\mathcal{K}}(b^{2}_{\varepsilon})=o(\varepsilon),\label{eq:comparisonatscales}
\end{equation}
where Brownian scaling and rotational invariance have been used. By
Brassesco \cite[Corollary, equation~(2.19), p.~1502]{Brassesco92},
we use 
\[
S_{\mathcal{K}}(b^{2}_{\varepsilon})\sim\kappa b^{-1/2}_{\varepsilon}\sim\kappa\varepsilon.
\]
Combining this with \eqref{eq:comparisonatscales} and \eqref{eq:scales}
gives 
\begin{equation}
|a_{\varepsilon}|^{1/2}S_{U}(|a_{\varepsilon}|^{2})\longrightarrow\kappa\sqrt{\alpha}.\label{eq:scalefinallimit}
\end{equation}
This is a limit at all large times, rather than only along a selected
subsequence. In fact, 
\[
\varepsilon\mapsto|a_{\varepsilon}|^{2}=|f(1-\varepsilon)|^{2}
\]
is continuous on $(0,\varepsilon_{0}]$, diverges as $\varepsilon\downarrow0$,
and is bounded on every closed subinterval away from zero. Its range
therefore contains every sufficiently large positive number; any choices
corresponding to times tending to infinity have $\varepsilon\to0$.
The limit in \eqref{eq:scalefinallimit} proves \eqref{eq:mainlimit}.
Applying $\eqref{eq:mainlimit}$ to both $f$ and $g$, with $\alpha(g)>0$,
gives
\[
\lim_{t\to\infty}\frac{S_{U}(t)}{S_{V}(t)}=\frac{\sqrt{\alpha(f)}}{\sqrt{\alpha(g)}}=\sqrt{L(f,g)}.
\]
Taking $g=\mathscr{k}$ yields $\eqref{eq:mainratio}$, completing
the proof of \Cref{thm:main}.

\section{Further consequences for exit times }\label{sec:consequences}

The ratio formula \eqref{eq:mainratio} gives the following comparison
\[
\lim_{t\to\infty}\frac{S_{U}(t)}{S_{\mathcal{K}}(t)}=\sqrt{\alpha(f)}.
\]
On can interpret it also as 
\[
\lim_{t\to\infty}\frac{S_{U}(t)}{S_{\mathcal{K}}(t)}=\sqrt{\frac{\alpha(f)}{1}}=\sqrt{\frac{\alpha(f)}{\alpha(\mathscr{k})}}=\sqrt{L(f,\mathscr{k})}.
\]
That is, we obtain
\begin{cor}
\label{cor:pairwise} Let $U=f(\D)$ and $V=g(\D)$ be Schlicht domains.
If $\alpha(f)<\alpha(g)$, then
\[
S_{U}(t)<S_{V}(t)
\]
for all sufficiently large $t$.
\end{cor}

\Cref{cor:pairwise} reveals that, whenever two Schlicht domains have
distinct Hayman indices, the one with the larger index has a strictly
greater probability

of a long Brownian stay for all sufficiently large times. When their
Hayman indices coincide and are positive, their survival probabilities
are asymptotically equivalent.

The limit \ref{eq:mainratio} carries a characterization of the finiteness
of the moment $\E_{0}\left(T^{p}_{f(\D)}\right)$ in the case $\alpha(f)>0$. 
\begin{prop}
\label{prop:hayman moment}If $\alpha(f)>0$, then, among positive
orders $p$, the moment $\E_{0}\left(T^{p}_{f(\D)}\right)$ is finite
if and only if $p<1/4$. In particular, the following implication
holds 
\begin{equation}
\alpha(f)>0\Longrightarrow\mathcal{H}(f(\mathbb{D}))=1/4.\label{hayman positive implication}
\end{equation}
\end{prop}

\begin{proof}
By $\eqref{eq:mainlimit}$, since $\alpha(f)>0$,
\[
S_{U}(t)\sim\kappa\sqrt{\alpha(f)}\,t^{-1/4},\qquad t\to\infty.
\]
The assertion follows from the identity
\[
\mathbf{E}_{0}(T^{p}_{U})=p\int^{\infty}_{0}t^{p-1}S_{U}(t)\,\dd t,\qquad p>0,
\]
and the integrability of $t^{p-5/4}$ at infinity if and only if $p<1/4$.
\end{proof}

\Cref{prop:hayman moment} In particular, Burkholder’s theorem and
\Cref{prop:hayman moment} imply:
\begin{center}
$\alpha(f)=0$ whenever $f\in\Sc\cap\mathbf{H}^{p}$ for some $p>1/2$. 
\par\end{center}

Since 
\[
\mathcal{H}(U)>\frac{1}{4}\Longrightarrow\E_{0}(T^{1/4}_{U})<\infty,
\]
we obtain the implication 
\[
\E_{0}(T^{1/4}_{U})<\infty\Longrightarrow\alpha(f)=0,
\]
which is stronger than \eqref{hayman positive implication}. Note
that the converse of \ref{hayman positive implication} need not to
be true. A counter example can be constructed using the approach in
\cite{EremenkoHayman99}. One can choose $f\in\Sc$ with infinitely
many zero coefficients and with 
\[
|a_{n}|>n/\log(n+1)
\]
 for infinitely many $n$. The gaps give $\alpha(f)=0$. If $f\in\mathbf{H}^{q}$
for some $q>1/2$, choose $1/2<p<\min(q,1)$. Cauchy's formula and
the growth theorem, with $r=1-1/n$, give
\[
|a_{n}|r^{n}\le M(r,f)^{1-p}\frac{1}{2\pi}\int^{2\pi}_{0}|f(re^{i\theta})|^{p}\,d\theta=O(n^{2-2p}),
\]
contradicting the large coefficients. Thus $h(f)=1/2$ by the classical
inclusion, and $\mathcal{H}(f(\D))=1/4$ by Burkholder. 

Combining our main theorem with Burkholder's theorem, we recover a
classical result of Hayman (see \cite{Girela99}), namely,
\[
\alpha(f)>0\quad\Longrightarrow\quad f\notin\mathbf{H}^{1/2},f\in\ensuremath{\mathbf{H}^{p}}\text{with }\ensuremath{p<1/2}.
\]
Our approach derives this analytic obstruction from the long-time
asymptotics of Brownian survival probabilities. 
\begin{example}
Consider the wedge with vertex at $-\frac{\pi}{4\beta}$ and half-aperture
$\beta$:
\[
W_{\beta}=\{z\in\mathbb{C}:|\arg(z+\frac{\pi}{4\beta})|<\beta\},\qquad0<\beta\leq\pi.
\]
$W_{\beta}$ is the range of the Schlicht function
\[
f_{\beta}(z)=\frac{\pi}{4\beta}\left[\left(\frac{1+z}{1-z}\right)^{2\beta/\pi}-1\right].
\]
Its Brownian--Hardy number is
\[
\mathcal{H}(W_{\beta})=\frac{\pi}{4\beta}.
\]
See \cite{Burkholder77,Mthesis}. More precisely,
\[
\E_{0}(T^{p}_{W_{\beta}})<\infty\Longleftrightarrow p<\frac{\pi}{4\beta}.
\]
The Brownian-Hardy number $\mathcal{H}(W_{\beta})>\frac{1}{4}$ as
long as $\beta<\pi$. That is, by \eqref{hayman positive implication},
the Hayman index of $W_{\beta}$ is zero for any $\beta<\pi$. In
particular, the only wedge $W_{\beta}$ of positive Hayman indices
is $W_{\pi}$ which is the Koebe domain. 
\end{example}

\begin{cor}
\label{cor:wedge containment} Let $U=f(\mathbb{D})$ be a Schlicht
domain. If $U$ is contained in some wedge of aperture strictly less
than $2\pi$, then $\alpha(f)=0$.
\end{cor}

\Cref{cor:wedge containment} immediately covers the following domains: 
\begin{itemize}
\item Every proper convex domain, since it must lies in a half-plane.
\item Every strip and half-strip.
\item The interior of a parabola.
\item Any irregular domain contained in a proper wedge.
\end{itemize}
\begin{example}[The range of the Hayman index is full.]
 \label{exa:family} The following family shows that the Hayman index
range is the entire segment $[0,1]$. For $0\le a\le1$, define 
\begin{equation}
f_{a}(z)=\frac{z\bigl(1-(1-a)z\bigr)}{(1-z)^{2}}.\label{eq:family}
\end{equation}
Then $f_{a}\in\Sc$ and $\alpha(f_{a})=a$. To check univalence when
$a>0$, put 
\[
q(z)=\frac{1+z}{1-z},\qquad c=\frac{1-a}{a}\ge0.
\]
A direct calculation gives 
\[
f_{a}(z)=\frac{a}{4}\bigl((q(z)+c)^{2}-(1+c)^{2}\bigr).
\]
The map $q+c$ takes $\D$ onto $\{\Ree w>c\}$, where squaring is
injective. Also $f_{a}(0)=0$ and $f_{a}'(0)=1$. The identity 
\[
f_{a}(z)=a\,\mathscr{k}(z)+(1-a)\frac{z}{1-z}
\]
gives $M(r,f_{a})\le ar/(1-r)^{2}+(1-a)r/(1-r)$; equality holds at
$z=r$. Hence $\alpha(f_{a})=a$. For $a=0$, the formula reduces
to $z/(1-z)$, a normalized half-plane map with index zero. For $a=1$,
it is the Koebe function. Writing $U_{a}=f_{a}(\D)$, Theorem~\ref{thm:main}
therefore gives 
\[
\lim_{t\to\infty}\frac{S_{U_{a}}(t)}{S_{\mathcal{K}}(t)}=\sqrt{a}.
\]
Every number in $[0,1]$ is attained. For every $0<a<1$, the domain
is non-Koebe but its Brownian-Hardy is still $1/4$, despite having
Hayman index strictly less than one.
\end{example}

\begin{rem}
\label{rem:momentrigidity} The preceding example makes explicit why
rigidity of the Hayman index must be distinguished from a statement
about the moment index. In particular, the uniqueness clause in the
sentence preceding Proposition~1 of \cite[p.~3]{BBM21}, asserting
that the Hardy number $\mathcal{H}(U)=1/4$ occurs only for Koebe
rotations, is not valid. One can verify this independently of Theorem~\ref{thm:main}:
for $a>0$ the boundary singularity of $f_{a}$ is of order two, so
$f_{a}\in\mathbf{H}^{q}$ exactly for $0<q<1/2$; Burkholder's Hardy
space-exit time correspondence \cite{Burkholder77} gives $\mathcal{H}(U_{a})=1/4$.
The rigidity used in the present paper is the correct assertion $\alpha(f)=1$
if and only if $f$ is a Koebe rotation. The particular case $a=1/2$
corresponds, up to normalization, to the conformal map considered
in Example $4.8$ of Boudabra, Buttigieg and Markowsky \cite{BBM23}. 
\end{rem}

The normalization can also be removed. If $V$ is a proper simply
connected domain, $z_{0}\in V$, and $F:\D\to V$ is the conformal
bijection normalized by $F(0)=z_{0}$ and $F'(0)=r>0$, put $f=(F-z_{0})/r\in\Sc$.
Brownian scaling gives 
\begin{equation}
\lim_{t\to\infty}t^{1/4}\mathbf{P}_{z_{0}}(T_{V}>t)=\kappa\sqrt{r\alpha(f)}=\kappa_{r}\sqrt{\alpha(f)},\,\,\,\,\kappa_{r}=\kappa\sqrt{r}.\label{eq:unnormalized}
\end{equation}
Here $r$ is the conformal radius of $V$ at $z_{0}$.

Our main result also provides evidence for an earlier conjecture by
Markowsky \cite{Markowsky11}, who conjectured, in particular, that
among all Schlicht domains, the Koebe domain maximizes every positive
moment of the Brownian exit time of order less than $1/4$. The following
proposition confirms this conjecture for orders sufficiently close
to the critical exponent and, furthermore, identifies the exact limiting
ratio of the corresponding moments.
\begin{prop}
\label{prop:mark} Let $U=f(\D)$ with $f\in\Sc$. Then
\[
\lim_{p\uparrow1/4}\left(\frac{1}{4}-p\right)\E_{0}(T^{p}_{U})=\frac{\kappa}{4}\sqrt{\alpha(f)}.
\]
\end{prop}

\begin{proof}
Recall that
\[
\E_{0}(T^{p}_{U})=p\int^{\infty}_{0}t^{p-1}S_{U}(t)\dd t.
\]
By \Cref{thm:main}, for every $\varepsilon>0$ there exists $t_{0}>1$
such that
\[
\left|t^{1/4}S_{U}(t)-\kappa\sqrt{\alpha(f)}\right|<\varepsilon,\qquad t\geq t_{0}.
\]
Splitting the integral at $t_{0}$ and observing that
\[
\left(\frac{1}{4}-p\right)\int^{\infty}_{t_{0}}t^{p-5/4}\dd t=t^{p-1/4}_{0}\longrightarrow1
\]
as $p\uparrow1/4$, while the contribution of the bounded interval
vanishes after multiplication by $1/4-p$, we obtain, by letting $\varepsilon\downarrow0$,
\[
\lim_{p\uparrow1/4}\left(\frac{1}{4}-p\right)\E_{0}(T^{p}_{U})=\frac{\kappa}{4}\sqrt{\alpha(f)}.
\]
\end{proof}

\Cref{prop:mark} provide an estimate of $\E_{0}[T^{p}_{U}]$ near
the critical exponent $1/4$ when $\alpha(f)>0$, i.e
\[
\mathbf{E}_{0}(T^{p}_{U})=\frac{\kappa\sqrt{\alpha(f)}}{4(1/4-p)}+o\left(\frac{1}{1/4-p}\right).
\]
If $g$ is a Schlicht function of range $V$ with $\alpha(g)>0$,
then 
\[
\lim_{p\uparrow1/4}\frac{\E_{0}(T^{p}_{U})}{\E_{0}(T^{p}_{V})}=\sqrt{L(f,g)}.
\]
In particular
\[
\lim_{p\uparrow1/4}\frac{\E_{0}(T^{p}_{U})}{\E_{0}(T^{p}_{\mathcal{K}})}=\sqrt{\alpha(f)}.
\]
Therefore, Markowsky conjecture partially holds: if $U$ is not a
rotation of the Koebe domain, there exists $p_{0}(U)\in(0,1/4)$ such
that
\[
\E_{0}(T^{p}_{U})<\E_{0}(T^{p}_{\mathcal{K}}),\qquad p_{0}(U)<p<\frac{1}{4}.
\]

The estimate \eqref{eq:weakbound} provides a probabilistic derivation
of the following classical sharp inclusion.
\begin{thm}
Every Schlicht function belongs to Hardy spaces $\mathbf{H}^{p}$
for $0<p<1/2$. Furthermore, the threshold is sharp.
\end{thm}

\begin{proof}
Let $f\in\Sc$ and $U=f(\D)$. By $\eqref{eq:weakbound}$
\[
S_{U}(t)\le\min\{1,4t^{-1/4}\},\qquad t>0.
\]
For $0<q<1/4$, the layer cake representation of the expectation gives
\[
\mathbf{E}_{0}(T^{q}_{U})=q\int^{\infty}_{0}t^{q-1}S_{U}(t)\,\dd t\le1+\frac{4q}{\frac{1}{4}-q}<\infty.
\]
Burkholder's correspondence in \cite{Burkholder77} states that, for
every $p>0$, 
\[
f\in\mathbf{H}^{p}\quad\Longleftrightarrow\quad\mathbf{E}_{0}(T^{p/2}_{U})<\infty.
\]
Taking $q=p/2$ proves the asserted inclusion. To verify sharpness,
consider the Koebe function $\mathscr{k}(z)=z/(1-z)^{2}$. For $0<|\theta|\le\pi$,
\[
|\mathscr{k}(e^{i\theta})|^{1/2}=\frac{1}{|1-e^{i\theta}|}\sim\frac{1}{|\theta|}\qquad(\theta\to0).
\]
This boundary function is not integrable. Fatou's lemma therefore
implies
\[
\sup_{0<r<1}\int^{\pi}_{-\pi}|\mathscr{k}(re^{i\theta})|^{1/2}\,\dd\theta=\infty,
\]
so $\mathscr{k}\notin\mathbf{H}^{1/2}$. 
\end{proof}

It is worth noting that Burkholder \cite{Burkholder1975} used the
classical inclusion $\Sc\subset\mathbf{H}^{p}$, $0<p<1/2$, together
with his correspondence theorem, to deduce the finiteness of Brownian
exit-time moments of order less than $1/4$. Interestingly, our argument
proceeds in the reverse direction. The Green function estimate, combined
with the truncation argument, establishes the finiteness of these
moments independently of the Hardy-space inclusion. Burkholder's correspondence
then allows us to recover the latter through a probabilistic argument.

It was observed in \cite{Mthesis} that $\E_{x}(\log(1+T_{U}))$ is
finite for every Schlicht domain $U$. We complement this observation
by establishing the absolute integrability of the logarithm of the
exit time for every interior starting point.
\begin{cor}[Logarithmic integrability of the exit time]
 \label{cor:log exit} Let $U$ be a Schlicht domain and $x\in U$.
Then
\[
\E_{x}(|\log T_{U}|)<\infty.
\]
\end{cor}

\begin{proof}
Write
\[
|\log T_{U}|=\log^{+}T_{U}+\log^{-}T_{U},
\]
where $\log^{+}(x)=\max(0,\log(x))$ and $\log^{-}(x)=\max(0,-\log(x))$.
For the positive part, fix $0<p<1/4$. By the preceding result and
the independence of the finiteness of exit-time moments from the starting
point, established by Burkholder \cite{Burkholder77}, we have $\E_{x}(T^{p}_{U})<\infty$.
Consequently,
\[
\E_{x}(\log^{+}T_{U})\leq\frac{1}{p}\E_{x}(T^{p}_{U})<\infty.
\]
For the negative part, choose $r>0$ such that $B(x,r)\subset U$
and put $\sigma=T_{B(x,r)}$. Since $\sigma\leq T_{U}$, optional
stopping applied to the martingale $|B_{t}-x|^{2}-2t$ yields
\[
r^{2}\mathbf{P}_{x}(T_{U}\leq t)\leq2t.
\]
Consequently,
\[
\E_{x}(\log^{-}T_{U})\leq\frac{2}{r^{2}}<\infty
\]
Combining the two estimates proves the assertion. Notice that simple
connectivity is needed only in the argument concerning the positive
part.
\end{proof}

\begin{rem}
The preceding proof highlights a distinction between the two parts
of the logarithmic moment. The integrability of the negative part
is guaranteed by the local geometry of the domain around the starting
point, whereas that of the positive part depends on the global behaviour
of the exit-time distribution. Simple connectivity is a sufficient
condition for the latter in proper planar domains. Consequently, for
every planar domain $U$ and $x\in U$,
\[
\E_{x}(\log(1+T_{U}))<\infty\quad\Longleftrightarrow\quad\E_{x}(|\log T_{U}|)<\infty,
\]
an equivalence which fails for arbitrary positive random variables.
\end{rem}

\section{The heat equation and the spatial survival profile }\label{spatial:section}

The survival function has a direct interpretation as a temperature.
Consider the heat flow 
\begin{equation}
\begin{cases}
\partial_{t}u_{U}=\tfrac{1}{2}\Delta_{x}u_{U}, & t>0,\ x\in U,\\
u_{U}(t,x)=0, & t>0,\ x\in\partial U,\\
u_{U}(0,x)=1, & x\in U.
\end{cases}\label{spatial:heat-equation}
\end{equation}
The initial condition is understood at interior points; boundary values
are imposed for positive times. The bounded Dirichlet heat solution
of \ref{spatial:heat-equation} is given by 
\[
u_{U}(t,x)=S_{U}(t,x)=\int_{U}p_{U}(t,x,y)\dd A(y).
\]
The semigroup and Brownian representations are standard; see \cite{Davies89,PortStone78}.
Theorem~\ref{thm:main} identifies the leading temperature at the
normalized origin. We now determine its spatial profile.

The tail coefficient also has a precise dependence on the starting
point. For a proper simply connected domain $U$ and $x\in U$, let
$r_{U}(x)$ denote the conformal radius of $U$ seen from $x$: if
$F:\D\to U$ is conformal and $F(0)=x$, then $r_{U}(x)=|F'(0)|$.
In particular, if $U=f(\D)$ and $a\in\D$, then 
\begin{equation}
r_{U}(x)=r_{U}(f(a))=(1-|a|^{2})|f'(a)|=(1-|f^{-1}(x)|^{2})|f'(f^{-1}(x))|.\label{spatial:radius}
\end{equation}
Formula \eqref{spatial:radius} is obtained using the relation 
\[
F=f\circ\varphi_{a},\,\,\,\,\varphi_{a}:z\mapsto\dfrac{z+a}{1+\bar{a}z}.
\]
Thus $r_{U}$ is continuous and bounded on each compact subset of
$U$. 
\begin{lem}[Estimates at an arbitrary starting point]
 \label{spatial:centered-bounds} For every proper simply connected
domain $U$, every $x\in U$, and $t>0$, 
\begin{align}
G_{U}(x,y) & \le\frac{\sqrt{r_{U}(x)}}{\pi\sqrt{|y-x|}}, &  & y\in U\setminus\{x\},\label{spatial:centered-green}\\
S_{U}(t,x) & \le\min\{1,4\sqrt{r_{U}(x)}\,t^{-1/4}\}.\label{spatial:centered-survival}
\end{align}
\end{lem}

\begin{proof}
Put $r=r_{U}(x)$ and $V=(U-x)/r$. A conformal map from $\D$ onto
$U$ taking $0$ to $x$ can be chosen with derivative $r$ at $0$.
Hence $V$ is Schlicht. Conformal invariance of the Green function
and Brownian scaling give
\[
G_{U}(x,y)=G_{V}\left(0,\frac{y-x}{r}\right),\qquad S_{U}(t,x)=S_{V}(t/r^{2},0).
\]
Applying $\eqref{eq:universalgreen}$ and $\eqref{eq:weakbound}$
to $V$ proves both estimates.
\end{proof}

The preceding results describe Brownian motion started at the origin.
The following main result extends the survival asymptotic to arbitrary
starting points in $U$, retaining the exponent $1/4$ and identifying
the dependence of the leading coefficient on the starting point.
\begin{thm}
\label{spatial:profile} Let $U=f(\D)$ with $f\in\Sc$. The following
statements hold.
\begin{itemize}
\item The limit 
\begin{equation}
A_{U}(x)\coloneqq\frac{1}{\kappa}\lim_{t\to\infty}t^{1/4}S_{U}(t,x)\label{spatial:A-definition}
\end{equation}
exists for every $x\in U$ and defines a nonnegative harmonic function.
Furthermore, for every nonnegative integer $k$, 
\begin{equation}
\frac{1}{\kappa}t^{1/4}S_{U}(t,\cdot)\longrightarrow A_{U}\quad\mathrm{in}\ C^{k}_{\mathrm{loc}}(U).\label{spatial:interior-convergence}
\end{equation}
\item If $\alpha(f)=0$, then $A_{U}\equiv0$. If $\alpha=\alpha(f)>0$
and $\xi_{0}\in\partial\D$ is the direction of maximal growth, define
the normalization 
\[
H_{U}\coloneqq\frac{A_{U}}{\sqrt{\alpha}}.
\]
Then $H_{U}(0)=1$ and 
\begin{equation}
H_{U}(f(a))=\frac{1-|a|^{2}}{|\zeta_{0}-a|^{2}},\qquad a\in\D.\label{spatial:Poisson-profile}
\end{equation}
In both cases, 
\begin{equation}
0\le A_{U}(x)\le\sqrt{r_{U}(x)}.\label{spatial:boundary-bound}
\end{equation}
Consequently, $A_{U}$ extends continuously by zero at every finite
boundary point of $U$.
\end{itemize}
\end{thm}

\begin{proof}
For $a\in\D$, put 
\begin{equation}
\phi_{a}(\xi)=\frac{a+\xi}{1+\bar{a}\xi},\qquad c_{a}=(1-|a|^{2})f'(a),\qquad g_{a}(\xi)=\frac{f(\phi_{a}(\xi))-f(a)}{c_{a}}.\label{spatial:recentered-map}
\end{equation}
Then $g_{a}\in\Sc$ and $|c_{a}|=r_{U}(f(a))$. Brownian scaling and
rotational invariance, followed by \Cref{thm:main} applied to $g_{a}$,
give existence of \eqref{spatial:A-definition} and the identity 
\begin{equation}
A_{U}(f(a))=\sqrt{r_{U}(f(a))\alpha(g_{a})}.\label{spatial:A-recentered}
\end{equation}
Since $0\le\alpha(g_{a})\le1$, this also proves \eqref{spatial:boundary-bound}.
We next prove harmonicity and the asserted local convergence. The
idea is to observe the survival probability in a fixed window of time
around a large time $T$. This lets us use the heat equation to prove
that the limiting spatial profile $A_{U}(x)$ is harmonic. For $T$
tending to infinity, consider 
\[
u_{T}(s,x)=T^{1/4}S_{U}(T+s,x).
\]
On each compact space--time cylinder in $\R\times U$, these functions
are defined for all sufficiently large $T$ and satisfy the equation
\[
\partial_{s}u_{T}=\tfrac{1}{2}\Delta_{x}u_{T}.
\]
By \eqref{spatial:centered-survival}, 
\[
u_{T}(s,x)\le4\sqrt{r_{U}(x)}\left(\frac{T}{T+s}\right)^{1/4}.
\]
The right-hand side is uniformly bounded on every such cylinder. Interior
estimates for the heat equation \cite{Evans10} consequently give
locally uniform bounds for all derivatives of $u_{T}$ and subsequential
convergence in $C^{k}$ on compact subsets, for every finite $k$.
In particular, along each such subsequence, the first time derivative
and the second spatial derivatives converge locally uniformly to the
corresponding derivatives of the limit, so the limit also satisfies
the heat equation.On the other hand, \eqref{spatial:A-definition}
already implies the pointwise limit 
\[
u_{T}(s,x)\longrightarrow\kappa A_{U}(x),\,\,\,T\rightarrow\infty
\]
for every fixed $(s,x)$. Hence every subsequential smooth limit coincides
with $\kappa A_{U}(x)$ and is independent of $s$. Passing to the
limit in the heat equation along such a subsequence gives
\[
0=\partial_{s}(\kappa A_{U}(x))=\frac{\kappa}{2}\Delta_{x}A_{U}(x).
\]
Thus $A_{U}$ is harmonic. Since every subsequence admits a further
subsequence converging to the same limit, the whole family converges
locally in every $\mathcal{C}^{k}$. Setting $s=0$ proves $\eqref{spatial:interior-convergence}$.
At the origin, \Cref{thm:main} gives $A_{U}(0)=\sqrt{\alpha(f)}$.
If $\alpha(f)=0$, the minimum principle applied to the nonnegative
harmonic function $A_{U}$ yields $A_{U}\equiv0$. Suppose now that
$\alpha=\alpha(f)>0$. For fixed $a\in\D$, write 
\[
P_{\xi_{0}}(a)=\frac{1-|a|^{2}}{|\zeta_{0}-a|^{2}}\,\,\,\,\,\text{(Poisson kernel at \ensuremath{\xi_{0}})}.
\]
At this stage, we know that the functions $H_{U}\circ f$ and $P_{\xi_{0}}$
share three properties:
\begin{enumerate}
\item Both are harmonic on $\mathbb{D}$. 
\item Both are strictly positive. For $H_{U}\circ f$ , we know that $H_{U}\circ f\geq0$
along with $\left(H_{U}\circ f\right)(0)>0$. So the strong minimum
principle rules out an interior zero. For $P_{\xi_{0}}$, positivity
follows directly from its formula.
\item Both equal $1$ at the origin. 
\end{enumerate}
Therefore the difference
\[
H_{U}\circ f-P_{\xi_{0}}
\]
is harmonic and vanishes at the origin. To conclude \Cref{spatial:Poisson-profile},
we are going to show that $H_{U}\circ f-P_{\xi_{0}}$ is nonnegative.
Recall 
\[
\begin{aligned}\left(H_{U}\circ f\right)(a) & =\sqrt{\frac{|c_{a}|\alpha(g_{a})}{\alpha}}\\
 & =\sqrt{\frac{|c_{a}|}{\alpha(f)}}\cdot\sqrt{\alpha(g_{a})}
\end{aligned}
\]
Motivated by the direction of maximal growth $\xi_{0}$ of $f$, we
examine the behaviour of $g_{a}$ along the curve $r\in(0,1)\mapsto\omega_{r}=\phi^{-1}_{a}(r\xi_{0})$,
which approaches the boundary point $\omega=\phi^{-1}_{a}(\xi_{0})$
as $r\uparrow1$. We have 
\[
\omega_{r}=\frac{r\xi_{0}-a}{1-\bar{a}r\xi_{0}}.
\]
Thus
\[
1-|\omega_{r}|^{2}=\frac{|1-\bar{a}r\xi_{0}|^{2}-|r\xi_{0}-a|^{2}}{|1-\bar{a}r\xi_{0}|^{2}}=\frac{(1-|a|^{2})(1-r^{2})}{|1-\bar{a}r\xi_{0}|^{2}}.
\]
Therefore 
\begin{equation}
\lim_{r\uparrow1}\frac{1-|\omega_{r}|}{1-r}=\frac{1-|a|^{2}}{|\xi_{0}-a|^{2}}=P_{\xi_{0}}(a).\label{eq:radial estimate}
\end{equation}
Since $|\omega_{r}|\to1$ as $r\uparrow1$, the definition of the
Hayman index gives
\begin{align*}
\alpha(g_{a}) & =\lim_{r\uparrow1}(1-|\omega_{r}|)^{2}M(|\omega_{r}|,g_{a})\\
 & \geq\lim_{r\uparrow1}(1-|\omega_{r}|)^{2}|g_{a}(\omega_{r})|\\
 & =\frac{1}{|c_{a}|}\lim_{r\uparrow1}\left(\frac{1-|\omega_{r}|}{1-r}\right)^{2}(1-r)^{2}|f(r\xi_{0})-f(a)|\\
 & =\frac{\alpha(f)}{|c_{a}|}P_{\xi_{0}}(a)^{2}.
\end{align*}
It follows that 
\[
\left(H_{U}\circ f\right)(a)=\sqrt{\frac{|c_{a}|\alpha(g_{a})}{\alpha}}\geq P_{\xi_{0}}(a).
\]
Therefore the difference $H_{U}\circ f-P_{\xi_{0}}$ is nonnegative
and it attains its minimum at interior point $a=0$. The minimum principle
makes it identically zero, i.e.
\[
H_{U}\circ f=P_{\xi_{0}}.
\]
which completes the proof of \Cref{spatial:Poisson-profile}.
\end{proof}

Spatial profiles in Brownian survival asymptotics also appear in the
cone setting. Bañuelos and Smits show that the leading coefficient
is proportional to a positive homogeneous harmonic function determined
by the first Dirichlet eigenfunction of the spherical cross-section
in $\R^{n}$ \cite{BanuelosSmits97}. Our result concerns Schlicht
domains with positive Hayman index, without assuming conical geometry
or dilation invariance. It identifies the spatial coefficient explicitly
as $\kappa\sqrt{|c_{a}|\alpha(g_{a})}$ with $a=f^{-1}(x)$ , thereby
connecting the long-time survival profile with the Hayman index of
the conformal map normalized at the starting point.

The estimate \eqref{eq:radial estimate}, established in the previous
proof, also reads as 
\[
\lim_{r\uparrow1}\frac{1-|\phi_{a}(r\zeta_{0})|}{1-|r\phi_{a}(\zeta_{0})|}=P_{\xi_{0}}(-a).
\]
Geometrically, it compares the variation of the modulus of $\phi_{a}(r\zeta_{0})$
against the variation of the modulus of $r\phi_{a}(\zeta_{0})$ when
$r\uparrow1$. We obtain 
\[
|\phi_{a}(r\zeta_{0})|=1-P_{\xi_{0}}(-a)(1-r)+o(1-r)
\]


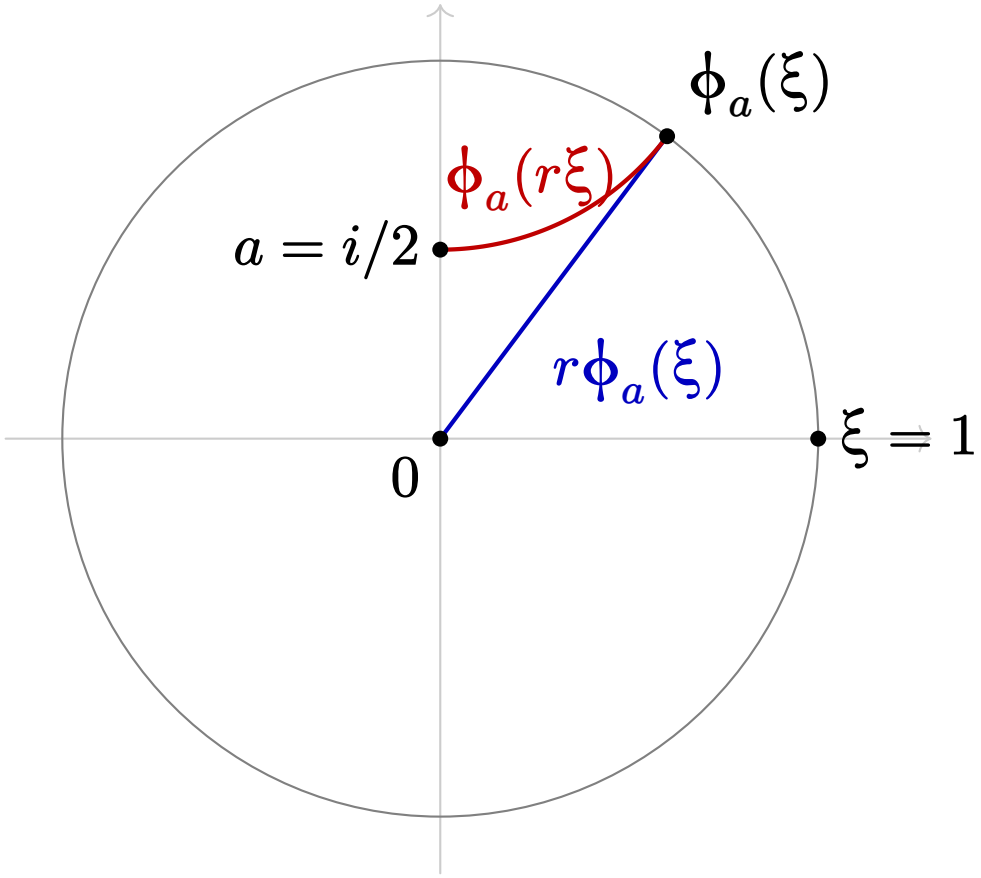
\begin{figure}[H]
\centering
\begin{tikzpicture}[scale=2.5, line cap=round]
  \coordinate (O) at (0,0);
  \coordinate (A) at (0,0.5);
  \coordinate (B) at (0.6,0.8);
\draw[->, gray!40, thin] (-1.15,0) -- (1.30,0);
\draw[->, gray!40, thin] (0,-1.15) -- (0,1.15);
  \draw[gray] (O) circle (1);

  \draw[blue!75!black, thick] (O) -- (B)
    node[pos=0.40, below right] {$r\phi_a(\xi)$};

  \draw[red!75!black, thick]
    plot[domain=0:1, samples=60]
    ({3*\x/(4+\x*\x)}, {2*(1+\x*\x)/(4+\x*\x)});
  \node[red!75!black, above] at (0.24,0.55) {$\phi_a(r\xi)$};

  \fill (O) circle (0.6pt) node[below left] {$0$};
  \fill (A) circle (0.6pt) node[left] {$a=i/2$};
  \fill (B) circle (0.6pt) node[above right] {$\phi_a(\xi)$};
  \fill (1,0) circle (0.6pt) node[right] {$\xi=1$};
\end{tikzpicture}
\caption{As $r$ increases from $0$ to $1$, the radius
$r\phi_a(\xi)$ and the circular arc $\phi_a(r\xi)$ approach
the same boundary point.}
\label{fig:automorphism-radius}
\end{figure}
\begin{example}
\label{exa:HU examples} The formula \eqref{spatial:Poisson-profile}
can be formulated as 
\[
H_{U}(x)=\frac{1-|f^{-1}(x)|^{2}}{|\zeta_{0}-f^{-1}(x)|^{2}},\qquad x\in U.
\]
In particular, $H_{U}$ is calculable for several typical shapes.
\end{example}

\begin{itemize}
\item Koebe domain: 
\[
H_{\mathcal{K}}(z)=\operatorname{Re}\sqrt{1+4z}.
\]
\item The exterior of a parabola: Taking $a=1/2$ in \Cref{exa:family},
we obtain
\[
U_{1/2}=\left\{ x+iy:x>-\frac{3}{8}-2y^{2}\right\} ,\qquad\alpha(f_{1/2})=\frac{1}{2}.
\]
\end{itemize}
Since
\[
1+2f_{1/2}(z)=\frac{1}{(1-z)^{2}},
\]
we obtain
\[
H_{U_{1/2}}(z)=2\Ree\sqrt{1+2z}-1.
\]

A useful corollary of \Cref{spatial:profile} is that we are able
to recover the Hayman index of $g_{a}$, a Schlicht function precomposed
with a disc automorphism.
\begin{cor}[The Hayman index under recentering]
 \label{spatial:recentered-index} With the notation of \eqref{spatial:recentered-map},
if $\alpha(f)>0$, then 
\begin{equation}
\alpha(g_{a})=\left(\frac{P_{\xi_{0}}(a)}{\sqrt{|c_{a}|}}\right)^{2}\alpha(f),\qquad a\in\D.\label{spatial:exact-index}
\end{equation}
If $\alpha(f)=0$, then $\alpha(g_{a})=0$ for every $a\in\D$. In
particular, normalized recentring preserves positivity of the Hayman
index..
\end{cor}

We record that the index formula \eqref{spatial:exact-index} appeared
in the work of I. Basiveli\v{c} \cite{Bazilevic83}. Here we recover
it as a consequence of the Poisson-kernel representation of the Brownian
survival profile. \Cref{spatial:exact-index} also shows that the
Hayman index spans $(0,1]$ ( the endpoint $0$ is attained by the
identity function). 
\begin{prop}[Convergence at finite boundary points]
 \label{spatial:zero-extension} Extend $S_{U}(t,\cdot)$ and $A_{U}$
by zero outside $U$. Then 
\[
t^{1/4}S_{U}(t,\cdot)\longrightarrow\kappa A_{U}
\]
locally uniformly on $\C$.
\end{prop}

\begin{proof}
First, recall the Koebe $1/4$-theorem, which asserts that 
\[
\sqrt{r_{U}(x)}\le2\sqrt{\operatorname{dist}(x,\partial U)}.
\]
 Hence, by \eqref{spatial:centered-survival}, we get
\[
t^{1/4}S_{U}(t,x)\le8\sqrt{\dist(x,\partial U)}.
\]
Together with \eqref{spatial:boundary-bound}, this makes both functions
uniformly small near the finite boundary, independently of $t$. On
any fixed compact set, the points of $U$ at distance at least $\delta>0$
from its boundary form a compact subset of $U$, where \eqref{spatial:interior-convergence}
applies. First letting $t$ tend to infinity and then $\delta$ decrease
to zero proves the claim. 
\end{proof}

\section{The Dirichlet heat kernel and localized heat flow }\label{sec:heat-kernel}

We now extend the Green-operator argument to the heat kernel itself.
Throughout the positive-index case, $H_{U}$ denotes the harmonic
function in \eqref{spatial:Poisson-profile}, normalized by $H_{U}(0)=1$.
\begin{thm}
\label{thm:kernel-main} Let $U=f(\D)$ with $f\in\Sc$. If $\alpha=\alpha(f)>0$,
then 

\begin{equation}
\lim_{t\to\infty}t^{3/2}p_{U}(t,x,y)=\frac{\alpha}{(2\pi)^{3/2}}H_{U}(x)H_{U}(y),\qquad x,y\in U.\label{kernel:main-limit}
\end{equation}
If $\alpha(f)=0$, then 
\begin{equation}
\lim_{t\to\infty}t^{3/2}p_{U}(t,x,y)=0,\qquad x,y\in U.\label{kernel:zero-limit}
\end{equation}
The convergence is uniform on compact subsets of $U\times U$. 
\end{thm}

The two limits \eqref{kernel:main-limit} and \eqref{kernel:zero-limit}
can be unified in one formula 
\begin{equation}
\lim_{t\to\infty}t^{3/2}p_{U}(t,x,y)=\frac{A_{U}(x)A_{U}(y)}{(2\pi)^{3/2}},\qquad x,y\in U.\label{eq:unified limit}
\end{equation}
\Cref{thm:kernel-main}, through \eqref{eq:unified limit}, asserts
that the limiting kernel factorizes into a product of the same positive
harmonic profile at the starting and terminal points. Thus, at leading
order for large times, the spatial dependence is separable: the starting
point and the destination contribute through the factors $H_{U}(x)$
and $H_{U}(y)$, respectively. A trace of a similar independence result
can be tracked in \cite{Collet16} where the authors studied multicone
domains. 

The separability of spatial variables $x,y$ in the asymptotic behavior
of the heat kernel was touched upon in Pinchover work \cite{Yehuda06}.
Therein, the author investigated the shape of the ratio limit 
\begin{equation}
\lim_{t\to\infty}\frac{p_{U}(t,x,y)}{p_{U}(t,x_{0},y_{0})}.\label{ratio limit}
\end{equation}
Pinchover observed that, even when \eqref{ratio limit} exists, its
factorization into a product of harmonic functions may fail. Our result
showed that, in positive Hayman index regime, the limit \eqref{ratio limit}
factors in $x,y$ with an exact value equal to
\[
\frac{H_{U}(x)H_{U}(y)}{H_{U}(x_{0})H_{U}(y_{0})}.
\]
For bounded domains, the first term in the Dirichlet eigenfunction
expansion gives the same factorization, with the first eigenfunction
in place of $H_{U}$. Thus, within the Schlicht class, a ratio limit
that exists can fail to factor only on an unbounded domain of zero
Hayman index.

Before giving the proof of \Cref{thm:kernel-main}, we need a few
intermediate results.

\subsection{A general kernel bound and the slit constant}
\begin{lem}
\label{kernel:three-piece} For every planar domain $V$, $x,y\in V$,
and $t>0$, 
\begin{equation}
p_{V}(t,x,y)\le\frac{3}{2\pi t}S_{V}(t/3,x)S_{V}(t/3,y).\label{kernel:three-piece-bound}
\end{equation}
Consequently, for a proper simply connected domain $U$, 
\begin{equation}
t^{3/2}p_{U}(t,x,y)\le C\sqrt{r_{U}(x)r_{U}(y)},\label{kernel:centered-bound}
\end{equation}
where $C$ is an absolute constant. 
\end{lem}

\begin{lem}
\label{lem:kernel-koebe} The decay of the diagonal transition kernel
of the Koebe domain is 
\begin{equation}
p_{\mathcal{K}}(t,0,0)\sim\frac{1}{(2\pi)^{3/2}}t^{-3/2},\,\,\,t\rightarrow\infty.\label{kernel:koebe-diagonal}
\end{equation}
\end{lem}

\begin{proof}
It follows from Brassesco's exact angular-interval kernel \cite[Theorem~2, equation~(2.18)]{Brassesco92},
with opening $2\pi$.
\end{proof}

Assume $\alpha>0$ and rotate the maximal-growth direction to $1$,
as in \Cref{sec:scaling}. Keep $a_{\varepsilon}$, $\Omega_{\varepsilon}$,
and $D_{\varepsilon,\eta}$ from \Cref{sec:scaling,sec:truncations}.
For fixed $x\in U$, put $x_{\varepsilon}=x/a_{\varepsilon}$. Choose
a continuous path in $U$ from zero to $x$. Divided by $a_{\varepsilon}$,
such a path eventually lies in $B_{\eta}$. Thus $x_{\varepsilon}\in D_{\varepsilon,\eta}$
for every fixed $\eta>2$ and sufficiently small $\varepsilon$.

Recall that in \Cref{lem:truncatedgreen}, we investigated the behavior
of $\varepsilon^{-1}G_{D_{\varepsilon,\eta}}(0,z)$ as $\varepsilon\downarrow0$.
In order to build the proof of \Cref{thm:kernel-main}, we need to
track $G_{D_{\varepsilon,\eta}}$ pinned at the moving pole $x_{\varepsilon}$.
\begin{lem}[$\dagger$ Green columns with moving poles]
 \label{kernel:moving-columns} For fixed $\eta>2$ and $x\in U$,
extend the Green functions by zero to $B_{\eta}$. Then 
\begin{equation}
v_{\varepsilon,x}(z):=\varepsilon^{-1}G_{D_{\varepsilon,\eta}}(x_{\varepsilon},z)\longrightarrow H_{U}(x)h_{\eta}(z)\quad\mathrm{in}\ L^{2}(B_{\eta}),\label{kernel:column-limit}
\end{equation}
where again $h_{\eta}=\frac{1}{\pi}\Ree\left(z^{-1/2}-\frac{\sqrt{z}}{\eta}\right)$
(as in \eqref{eq:truncatedgreen}). The convergence is also locally
uniform in $z\in D_{\eta}$. 
\end{lem}

\Cref{kernel:moving-columns} implies a sharp estimate for the change
in weighted occupation times. It is an observation of independent
interest, which we deemed worth including. One can show that 
\[
\sup_{\|\psi\|_{L^{2}(B_{\eta})}\le1}\left|\E_{x_{\varepsilon}}\left(\int^{T_{D}}_{0}\psi(B_{s})\,ds\right)-\E_{0}\left(\int^{T_{D}}_{0}\psi(B_{s})\,ds\right)\right|=\varepsilon|H_{U}(x)-1|\sqrt{\frac{\eta}{3\pi}}+o(\varepsilon).
\]
Indeed, the occupation-time formula and $L^{2}$ duality show that
the supremum equals
\[
\|G_{D}(x_{\varepsilon},\cdot)-G_{D}(0,\cdot)\|_{2}.
\]
The assertion follows from \Cref{kernel:moving-columns} and the elementary
identity
\[
\|h_{\eta}\|^{2}_{L^{2}(B_{\eta})}=\frac{\eta}{3\pi}.
\]

\subsection{Recovering the kernel from Green operators}
\begin{lem}
$\dagger$ \label{kernel:bounded-limit} For fixed $\eta>2$, $t>0$,
and $x,y\in U$, there is a number $J_{\eta}(t)$ independent of $f$
such that 
\begin{equation}
\varepsilon^{-2}p_{D_{\varepsilon,\eta}}(t,x_{\varepsilon},y_{\varepsilon})\longrightarrow H_{U}(x)H_{U}(y)J_{\eta}(t).\label{kernel:bounded-limit-equation}
\end{equation}
\end{lem}

\begin{lem}[$\dagger$ A uniform kernel truncation estimate]
\label{kernel:truncation} For fixed $x,y\in U$ and $t>0$, all
$\eta>2$, and all sufficiently small $\varepsilon$, 
\begin{equation}
0\le p_{\Omega_{\varepsilon}}(t,x_{\varepsilon},y_{\varepsilon})-p_{D_{\varepsilon,\eta}}(t,x_{\varepsilon},y_{\varepsilon})\le C_{x,y,t}\varepsilon^{2}\eta^{-1/2}.\label{kernel:truncation-bound}
\end{equation}
The required smallness of $\varepsilon$ is independent of $\eta$. 
\end{lem}

\subsection{Proof of the heat-kernel theorem (\Cref{thm:kernel-main})}

If $\alpha(f)=0$, \Cref{spatial:profile} gives $S_{U}(t,x)=o(t^{-1/4})$
at every interior point. Inequality \eqref{kernel:three-piece-bound}
immediately proves \eqref{kernel:zero-limit}.

Suppose now that $\alpha>0$. Compare $\Omega_{\varepsilon}$ with
the scaled Koebe domain $\widehat{\Omega}_{\varepsilon}=b^{-1}_{\varepsilon}\mathcal{K}$
from \Cref{sec:mainproof}. For its pole at zero, the harmonic factor
is $H_{\mathcal{K}}(0)=1$. \Cref{kernel:bounded-limit,kernel:truncation},
first with fixed $\eta$ and then with $\eta\to\infty$, therefore
yield 
\begin{equation}
p_{\Omega_{\varepsilon}}(1,x_{\varepsilon},y_{\varepsilon})-H_{U}(x)H_{U}(y)p_{\widehat{\Omega}_{\varepsilon}}(1,0,0)=o(\varepsilon^{2}),\,\,\,\,\,\varepsilon\downarrow0.\label{kernel:scaled-comparison}
\end{equation}
More explicitly, after division by $\varepsilon^{2}$ the bounded-domain
difference tends to zero, while the limsup of the two truncation errors
is at most $C_{x,y}\eta^{-1/2}$. By planar heat-kernel scaling and
\Cref{lem:kernel-koebe}, 
\[
p_{\widehat{\Omega}_{\varepsilon}}(1,0,0)=b^{2}_{\varepsilon}p_{\mathcal{K}}(b^{2}_{\varepsilon},0,0)\sim\frac{b^{-1}_{\varepsilon}}{(2\pi)^{3/2}}\sim\frac{\varepsilon^{2}}{(2\pi)^{3/2}},\,\,\,\,\,\varepsilon\downarrow0.
\]
On the other hand, 
\begin{equation}
|a_{\varepsilon}|^{3}p_{U}(|a_{\varepsilon}|^{2},x,y)=|a_{\varepsilon}|p_{\Omega_{\varepsilon}}(1,x_{\varepsilon},y_{\varepsilon}).\label{kernel:physical-scaling}
\end{equation}
Since $|a_{\varepsilon}|\varepsilon^{2}\to\alpha$, equations \eqref{kernel:scaled-comparison}--\eqref{kernel:physical-scaling}
prove \eqref{kernel:main-limit} at the times $|a_{\varepsilon}|^{2}$.
The continuity and range argument in \Cref{sec:mainproof} gives the
limit at every sufficiently large time. Finally, inequality \eqref{kernel:centered-bound}
is locally uniform in $(x,y)$. The time-shifted functions 
\[
q_{T}(s,x,y)=T^{3/2}p_{U}(T+s,x,y)
\]
are defined on $(-T,\infty)\times U\times U$ and are locally uniformly
bounded on every compact subset of $\mathbb{R}\times U\times U$ for
all sufficiently large $T$. They satisfy 
\[
\partial_{s}q_{T}=\tfrac{1}{4}(\Delta_{x}+\Delta_{y})q_{T}.
\]
This identity follows because the heat kernel satisfies the heat equation
in either spatial variable. Interior parabolic estimates \cite{Evans10},
followed by the pointwise limits already proved, give locally uniform
convergence. This completes the proof of \Cref{thm:kernel-main}.
\begin{rem}
Taking$x=y=0$ and recalling that $H_{U}(0)=1$ in the positive-index
case yields the diagonal asymptotic of \Cref{thm:diagonal-introduction}.
The ratio formula and eventual Koebe maximality follow immediately
from Hayman's rigidity theorem.
\end{rem}

\subsection{Compactly supported initial heat}

We now turn to the large-time behavior of the heat flow with an arbitrary
compactly supported initial datum $\varphi$ and zero Dirichlet boundary
values. In other words
\begin{equation}
\begin{cases}
\partial_{t}\Xi=\tfrac{1}{2}\Delta_{x}\Xi, & t>0,\ x\in U,\\
\Xi(t,x)=0, & t>0,\ x\in\partial U,\\
\Xi(0,x)=\varphi, & x\in U,
\end{cases}\label{eq:general heat}
\end{equation}
with $\varphi\in C_{c}(U)$. The solution of \eqref{eq:general heat}
is given by
\[
\Xi^{\varphi}(t,x)=P^{U}_{t}\varphi(x)=\int_{U}p_{U}(t,x,y)\varphi(y)\dd A(y).
\]
The question is how much of the initial temperature distribution can
still be detected at large times. It turns out that, for a Schlicht
domain of positive Hayman index, both the temperature at a fixed point
and the total heat remaining in the domain depend, to leading order,
on a single quantity. 
\begin{thm}
\label{kernel:localized-heat} Let $\varphi\in\mathscr{C}_{c}(U)$
. If $\alpha(f)>0$, then, for every $x\in U$, 
\begin{align}
\lim_{t\to\infty}t^{3/2}\Xi^{\varphi}(t,x) & =\frac{\alpha(f)}{(2\pi)^{3/2}}H_{U}(x)\int_{U}H_{U}(y)\varphi(y)\dd A(y),\label{kernel:localized-pointwise}\\
\lim_{t\to\infty}t^{1/4}\int_{U}\Xi^{\varphi}(t,x)\dd A(x) & =\kappa\sqrt{\alpha(f)}\int_{U}H_{U}(y)\varphi(y)\dd A(y).\label{kernel:total-heat}
\end{align}
If $\alpha(f)=0$, both limits are zero. For nonnegative initial data
the second integral is the total remaining heat.
\end{thm}

For positive index and nonzero nonnegative initial data, the two coefficients
in \Cref{kernel:localized-heat} are strictly positive. Temperature
at a fixed point then decays like $t^{-3/2}$, whereas the total remaining
heat decays like $t^{-1/4}$. For signed data the weighted integral
may vanish, and the displayed limit then states that the corresponding
leading coefficient is zero. The uniform initial value one in \eqref{spatial:heat-equation}
is not compactly supported and has the different pointwise decay established
in \Cref{spatial:profile}.
\begin{proof}
For fixed $x$, the centered bound \eqref{kernel:centered-bound}
supplies a uniform integrable dominator on the compact support of
$\varphi$. Theorem~\ref{thm:kernel-main} and dominated convergence
prove \eqref{kernel:localized-pointwise}, including the zero-index
assertion. The integral of $|\Xi(t,\cdot)|$ is at most $\int_{U}|\varphi|$,
by symmetry and $S_{U}(t,y)\le1$. Fubini's theorem therefore gives
\[
\int_{U}\Xi^{\varphi}(t,x)\dd A(x)=\int_{U}\varphi(y)S_{U}(t,y)\dd A(y).
\]
Apply Theorem~\ref{spatial:profile} and \eqref{spatial:centered-survival};
the latter again provides a dominator on the compact support. This
proves \eqref{kernel:total-heat} and its zero-index counterpart. 
\end{proof}

The quantity 
\[
\mathbf{Q}^{\varphi}(t)\coloneqq\int_{U}\Xi^{\varphi}(t,x)\dd A(x)
\]
represents the total heat remaining in $U$ at time $t$ (subject
to one unit heat capacity per unit area). Tonelli’s theorem gives
\[
\mathbf{Q}^{\varphi}(t)=\int_{U}\varphi(y)S_{U}(t,y)dA(y).
\]
In particular, we obtain the balance 
\[
\underbrace{\mathbf{Q}^{\varphi}(0)}_{\text{initial heat}}=\underbrace{\mathbf{Q}^{\varphi}(t)}_{\text{heat still in the plate}}+\underbrace{\int_{U}\varphi(y)\left[1-S_{U}(t,y)\right]dA(y)}_{\text{heat lost through the edge by time }t}.
\]
We shall call the quantity
\begin{equation}
\iota_{U}(\varphi)\coloneqq\int_{U}H_{U}(y)\varphi(y)\dd A(y)\label{eq:H weighted}
\end{equation}
the $H_{U}$-weighted initial heat. \Cref{kernel:localized-heat}
provides the following representation of $\iota_{U}(\varphi)$: 
\[
{\displaystyle \iota_{U}(\varphi)=\lim_{t\to\infty}\frac{{\displaystyle \mathbf{Q}^{\varphi}(t)}}{{\displaystyle S_{U}(t,0)}}=\lim_{t\to\infty}\frac{{\displaystyle \mathbf{Q}^{\varphi}(t)}}{{\displaystyle \mathbf{Q}^{\delta_{0}}(t)}}.}
\]
That is, $\iota_{U}(\varphi)$ measures the heat remaining at large
times relative to that remaining from a unit point source at the origin.
With the aforementioned notations, \Cref{kernel:localized-pointwise,kernel:total-heat}
reads as 
\[
\lim_{t\to\infty}t^{3/2}\Xi^{\varphi}(t,x)=\frac{\alpha(f)}{(2\pi)^{3/2}}H_{U}(x)\iota_{U}(\varphi)
\]
and 
\[
\lim_{t\to\infty}t^{1/4}\mathbf{Q}^{\varphi}(t)=\kappa\sqrt{\alpha(f)}\iota_{U}(\varphi).
\]

\begin{prop}
\label{prop:same heat asymotoic} Suppose that $\alpha(f)>0$ and
let $\varphi_{1},\varphi_{2}\in C_{c}(U)$. The following assertions
are equivalent.
\begin{itemize}
\item The initial temperatures have the same $H_{U}$-weighted heat, namely,
\[
\iota_{U}(\varphi_{1})=\iota_{U}(\varphi_{2}).
\]
\item For some $x_{0}\in U$,
\end{itemize}
\[
\Xi^{\varphi_{1}}(t,x_{0})-\Xi^{\varphi_{2}}(t,x_{0})=o(t^{-3/2}).
\]

\begin{itemize}
\item For every $x\in U$,
\[
\Xi^{\varphi_{1}}(t,x)-\Xi^{\varphi_{2}}(t,x)=o(t^{-3/2}).
\]
\item The total remaining heats satisfy
\[
\mathbf{Q}^{\varphi_{1}}(t)-\mathbf{Q}^{\varphi_{2}}(t)=o(t^{-1/4}).
\]
\end{itemize}
\end{prop}

The equivalences follow immediately from \Cref{kernel:localized-heat},
the linearity of the heat semigroup and the strict positivity of $H_{U}$
throughout $U$. An interesting consequence of this characterization
is that a single interior observation point suffices to determine
whether two initial temperature distributions produce the same leading
asymptotic behaviour of the total remaining heat. This remains true
even when their supports are disjoint.

\Cref{prop:same heat asymotoic} encode this phenomenon: two nonnegative
initial temperatures with the same weighted integral have the same
leading asymptotics for both observations, even when their supports
are disjoint. For a concrete example, consider the Koebe domain $\mathcal{K}=\mathbb{C}\setminus(-\infty,-1/4]$.
Its normalized harmonic profile is $H_{\mathcal{K}}(z)=\Ree\sqrt{1+4z}$
(see \Cref{exa:HU examples}), so that $H_{\mathcal{K}}(0)=1$ and
$H_{\mathcal{K}}(3/4)=2$. Let $\varphi_{1}$ be a nonnegative continuous
radial probability density supported in $B(0,1/8)$, and set
\[
\varphi_{2}(z)\coloneqq\tfrac{1}{2}\varphi_{1}(z-3/4).
\]
The supports of $\varphi_{1}$ and $\varphi_{2}$ are disjoint, and
the two initial heat distributions have total masses $1$ and $1/2$,
respectively. By the mean-value property of harmonic functions, averaging
$H_{\mathcal{K}}$ against either translated unit-mass radial bump
gives its value at thecenter. Hence
\[
\iota_{\mathcal{K}}(\varphi_{1})=\int_{\mathcal{K}}H_{\mathcal{K}}\varphi_{1}\,dA=H_{\mathcal{K}}(0)=\tfrac{1}{2}H_{\mathcal{K}}(3/4)=\int_{\mathcal{K}}H_{\mathcal{K}}\varphi_{2}\,dA=\iota_{\mathcal{K}}(\varphi_{2}).
\]
Interestingly, the second configuration requires only half the initial
heat of the first one. Nevertheless,
\[
\lim_{t\to\infty}\frac{\mathbf{Q}^{\varphi_{1}}(t)}{\mathbf{Q}^{\varphi_{2}}(t)}=\lim_{t\to\infty}\frac{\Xi^{\varphi_{1}}(t,x)}{\Xi^{\varphi_{2}}(t,x)}=1,\qquad x\in\mathcal{K}.
\]
Thus, a suitable redistribution of the initial temperature can compensate
(discussed further in \Cref{sec:Conclusion}), in the long run, for
a reduction in the total initial heat. This example illustrates the
role of the geometry of the domain in determining the efficiency of
heat retention. 

\section{Coefficient ratios and their scope}

The coefficients of the Koebe function are $n$. Hayman's regularity
theorem therefore suggests replacing this coefficient sequence by
that of an arbitrary comparison map with positive Hayman index. The
following consequence makes this interpretation precise.
\begin{cor}[Comparison through Taylor coefficients]
\label{cor:coefficient-ratios} Let
\[
f(z)=z+\sum^{\infty}_{n=2}a_{n}z^{n},\qquad g(z)=z+\sum^{\infty}_{n=2}b_{n}z^{n}
\]
belong to $\Sc$, and suppose that $\alpha(g)>0$. Put $U=f(\D)$
and $V=g(\D)$. Then
\begin{align}
L(f,g) & =\left(\lim_{t\to\infty}\frac{S_{U}(t)}{S_{V}(t)}\right)^{2}\label{eq:coefficient-survival}\\
 & =\lim_{t\to\infty}\frac{p_{U}(t,0,0)}{p_{V}(t,0,0)}\label{eq:coefficient-kernel}
\end{align}
These identities remain valid when $\alpha(f)=0$.
\end{cor}

\begin{proof}
Dividing the survival limits in Theorem~\ref{thm:main} gives \eqref{eq:coefficient-survival}.
Dividing the diagonal heat-kernel limits in Theorem~\ref{thm:diagonal-introduction}
gives \eqref{eq:coefficient-kernel}. Both denominators have strictly
positive limiting coefficients. 
\end{proof}

Thus, the asymptotic relative growth of the Taylor coefficients of
two Schlicht functions admits both a probabilistic and a heat-kernel
interpretation. In particular, this purely analytic quantity can be
recovered from either of two Brownian observations, without explicit
knowledge of the underlying conformal maps. When $g=\mathscr{k}$,
we obtain 
\begin{equation}
\lim_{n\to\infty}\frac{|a_{n}|}{n}=\left(\lim_{t\to\infty}\frac{S_{U}(t)}{S_{\mathcal{K}}(t)}\right)^{2}=\lim_{t\to\infty}\frac{p_{U}(t,0,0)}{p_{\mathcal{K}}(t,0,0)}.\label{eq:coefficient-koebe-identity}
\end{equation}
 One may naturally wonder whether the assumption $\alpha(g)>0$ can
be relaxed by simply requiring the existence of a finite, strictly
positive limit of $|a_{n}/b_{n}|$. The following example shows that
this is insufficient, even for bounded Schlicht domains with analytic
Jordan boundaries and Taylor coefficients whose ratio is constant
from the second order onwards.
\begin{example}[Failure of an unrestricted coefficient comparison]
\label{ex:zero-index-coefficients} Define 
\begin{equation}
g(z)=\frac{z}{1-z/2},\qquad f(z)=\frac{3}{4}z+\frac{1}{4}g(z),\qquad U=f(\D),\quad V=g(\D).\label{eq:bounded-coefficient-example}
\end{equation}
Then $f,g\in\Sc$, both Hayman indices vanish, and
\begin{equation}
\left|\frac{a_{n}}{b_{n}}\right|=\frac{1}{4}\qquad(n\ge2),\label{eq:bounded-coefficient-ratio}
\end{equation}
whereas 
\begin{equation}
\lim_{t\to\infty}\frac{S_{U}(t)}{S_{V}(t)}=\lim_{t\to\infty}\frac{p_{U}(t,0,0)}{p_{V}(t,0,0)}=0.\label{eq:bounded-probabilistic-ratios}
\end{equation}
For $|z|\le1$,
\[
\vert\operatorname{Arg}(1-z/2)\vert\leq\pi/6.
\]
Therefore 
\[
\Ree g'(z)=\Ree(1-z/2)^{-2}>0,\qquad\Ree f'(z)=\frac{3}{4}+\frac{1}{4}\Ree g'(z)>0,
\]
which implies univalence of both maps as well their normalizations
are immediate. The strict derivative inequalities persist on a neighborhood
of $\overline{\D}$, so both images have analytic Jordan boundaries.
Expanding the geometric series gives 
\[
b_{n}=2^{1-n},\qquad a_{n}=\frac{1}{4}\,2^{1-n},\qquad n\ge2,
\]
which proves \eqref{eq:bounded-coefficient-ratio}. Since $g^{-1}(w)=w/(1+w/2)$,
we have
\[
w\in V\iff|w|<|1+w/2|\iff\left|w-\frac{2}{3}\right|<\frac{4}{3}.
\]
Consequently, $V=B(2/3,4/3)$.Also $|g(z)|<2$ and hence $|f(z)|<3/4+(1/4)\cdot2=5/4$
on $\D$. Thus $U\subset B(0,5/4)$. Both maps are bounded, so their
Hayman indices vanish.
\end{example}

Let $\lambda_{1}(W)$ denote the first Dirichlet eigenvalue of $-\Delta$
on a bounded domain $W$. Domain monotonicity, translation invariance,
and scaling give 
\begin{equation}
\lambda_{1}(U)\ge\frac{16}{25}\lambda_{1}(\D)>\frac{9}{16}\lambda_{1}(\D)=\lambda_{1}(V).\label{eq:bounded-eigenvalue-gap}
\end{equation}
For either $W=U$ or $W=V$, the Dirichlet spectral expansion and
positivity of the first eigenfunction yield 
\[
S_{W}(t)\sim c_{W}e^{-\lambda_{1}(W)t/2},\qquad p_{W}(t,0,0)\sim d_{W}e^{-\lambda_{1}(W)t/2},
\]
where $c_{W},d_{W}>0$; see \cite{Davies89}. The factor $1/2$ agrees
with our Brownian generator. The exponential survival rate is also
recorded in \cite{BBM22}. The strict gap \eqref{eq:bounded-eigenvalue-gap}
proves both limits in \eqref{eq:bounded-probabilistic-ratios}.

Thus, even exact proportionality of all Taylor coefficients beyond
the linear term may coexist with distinct exponential rates of decay
for both the survival probabilities and the diagonal heat kernels.

\section{Conclusion }\label{sec:Conclusion}

Finally, we conclude with a few remarks on the scope of our results
and some open questions arising from our investigation.
\begin{enumerate}
\item \textbf{The Hayman index from different perspectives.} Let $f=z+a_{2}z^{2}+\cdots\in\mathcal{S}$,
$U=f(\mathbb{D})$, and extend the Green function by zero outside
$U$. Then based on the proof of \Cref{lem:greenbound}, we can manage
to show that
\[
\lim_{R\to\infty}\pi\sqrt{R}\max_{|w|=R}G_{U}(0,w)=\sqrt{\alpha(f)}.
\]
For unbounded $U$, choose $r_{R}\in(0,1)$ with $M(r_{R},f)=R$.
Such a radius exists by continuity, and $r_{R}\uparrow1$ as $R\to\infty$.
By the maximum modulus principle, every preimage of a point of modulus
$R$ has modulus at least $r_{R}$, and equality is attained. Hence,
with zero extension,
\[
\pi\sqrt{R}\max_{|w|=R}G_{U}(0,w)=\sqrt{(1-r_{R})^{2}M(r_{R},f)}\,\frac{-\log r_{R}}{1-r_{R}}\longrightarrow\sqrt{\alpha(f)}.
\]
For bounded $U$ both sides of the limiting identity are zero.In particular,
we obtain four equivalent representations of the Hayman index:
\[
\begin{aligned}\alpha(f) & =\lim_{r\uparrow1}(1-r)^{2}M(r,f)\\[4pt]
 & =\lim_{n\to\infty}\frac{|a_{n}|}{n}\\
 & =\pi^{2}\lim_{R\to\infty}R\max_{|w|=R}G_{U}(0,w)^{2}\\[4pt]
 & =\frac{1}{\kappa^{2}}\lim_{t\to\infty}\sqrt{t}\,S_{U}(t)^{2}.
\end{aligned}
\]
\item \textbf{Comparisons at zero Hayman index.} Suppose that $\alpha(W)>0$
and $\alpha(U)=0$. Since both survival probabilities are positive
at every finite time, \Cref{thm:main} immediately yields
\[
\lim_{t\to\infty}\frac{S_{W}(t)}{S_{U}(t)}=\lim_{t\to\infty}\frac{1}{\frac{S_{U}(t)}{S_{W}(t)}}=\infty.
\]
In particular, this settles Conjecture $2$ of \cite{BBM21} whenever
$\alpha(W)>0$, since $\mathcal{H}(U)>\mathcal{H}(W)=1/4$ necessarily
implies $\alpha(U)=0$. Interestingly, the comparison remains valid
even when the two Brownian-Hardy numbers coincide, and requires no
spiral-likeness assumption on $W$. Furthermore, the exact survival
asymptotic for $W$ yields
\[
S_{W}(t)\geq Ct^{-1/4}
\]
for some $C>0$ and all sufficiently large $t$, providing the lower
bound sought in Conjecture $3$ of \cite{BBM21} even at the critical
exponent.
\item \textbf{After cancellation of the leading heat term.} For $\alpha(f)>0$,
two compactly supported continuous initial temperatures give the same
leading coefficients for both local and total heat exactly when they
have the same weighted integral $\iota_{U}$ (\Cref{prop:same heat asymotoic}).
Their supports can even be disjoint. At what order can their heat
flows first be distinguished? For their difference $\varphi$, the
leading coefficient vanishes. Under what geometric assumptions on
$U$ and moment conditions on $\varphi$ can one identify the first
nonvanishing asymptotic term of the local heat flow after cancellation
of its leading coefficient? A similar question arises for the total
remaining heat, provided that the latter does not vanish identically.
\item \textbf{Choosing where to place the initial heat.} Suppose $\alpha(f)>0$.
Fix a bounded region $B$ with $\overline{B}\subset U$ and suppose
that only an area $m$, with $0<m<|B|$, is available for heating.
Which open set $E\subset B$ of area $m$ requires the least initial
Dirichlet energy to produce a prescribed weighted integral $\iota_{0}>0$?
A temperature $\varphi\in H^{1}_{0}(E)$, extended by zero, is integrable
and supported in $\overline{B}$, so the locally uniform kernel and
survival limits still give both heat asymptotics. In the normalization
$\partial_{t}v=\tfrac{1}{2}\Delta v$, its Dirichlet energy equals
the initial rate of decrease of $\|P^{U}_{t}\varphi\|^{2}_{L^{2}(U)}$.
\\
For fixed $E$, let $w_{E}\in H^{1}_{0}(E)$ solve $-\Delta w_{E}=H_{U}$
weakly in $E$. Testing this equation against $\varphi$ and applying
Cauchy-Bunyakovsky-Schwarz gives
\[
\min_{\varphi\in H^{1}_{0}(E),\,\iota_{U}(\varphi)=\iota_{0}}\int_{E}|\nabla\varphi|^{2}\dd A=\frac{\iota^{2}_{0}}{\iota_{U}(w_{E})}.
\]
The minimum is attained by the nonnegative temperature 
\[
\varphi=\frac{\iota_{0}}{\iota_{U}(w_{E})}w_{E}.
\]
The remaining shape problem is to maximize $\iota_{U}(w_{E})$ over
the admissible heating regions. Even for $U=\mathcal{K}$ and $B$
a disc centered at the origin, can one characterize the location and
shape of an optimal region in relation to the slit?
\item \textbf{Normalization by survival at the origin.} When $\alpha(f)>0$,
we defined the normalized profile $H_{U}$ by 
\[
H_{U}(x)=\frac{A_{U}(x)}{\sqrt{\alpha(f)}}.
\]
In virtue of \Cref{thm:main,spatial:profile}, $H_{U}(x)$ is also
equal to 
\[
\lim_{t\to\infty}\frac{S_{U}(t,x)}{S_{U}(t,0)}.
\]
In particular, $H_{U}(x)$ measures the effect of moving the starting
point from $0$ to $x$ on the probability of a long stay. When $\alpha(f)=0$,
we have $A_{U}\equiv0$, so the quotient of the leading coefficients
takes the indeterminate form $0/0$. So, defining $H_{U}$ via normalizing
$A_{U}$ is no longer valid. By contrast, the survival ratio itself
is defined for every $t>0$. However, showing that such a ratio has
a limit when $t\rightarrow\infty$ remains an open question. We think
the limit may fail to exist though, because if shown, it will imply
that the long run survival probability $S_{U}(t,x)$ factors as 
\[
S_{U}(t,x)\sim H_{U}(x)\cdot S_{U}(t,0),\,\,\,\,t\rightarrow\infty.
\]
In other words, $S_{U}(t,x)$ separates time and space in the long
run, and so all starting points inside $U$ give the same shape of
long time decay. We believe it is not true in general. Nevertheless,
the ratio $\vert\frac{S_{U}(t,x)}{S_{U}(t,0)}\vert$ remains bounded.
\item \textbf{Admissible decay rates.} Set $\lambda=\lambda_{1}(\mathbb{D})/2$,
where $\lambda_{1}(\mathbb{D})$ is the first Dirichlet eigenvalue
of $-\Delta$ on $\mathbb{D}$. Then $S_{\mathbb{D}}(t)\sim c_{\mathbb{D}}e^{-\lambda t}$
for some $c_{\mathbb{D}}>0$. Then \Cref{cor:sandwich} gives
\[
e^{-\lambda t}\lesssim S_{V}(t)\lesssim\frac{1}{t^{\nicefrac{1}{4}}},\,\,\,t\longrightarrow\infty
\]
for any Schlicht domain $V$. The extremal roles of the unit disc
and the Koebe domain naturally raise the question of which intermediate
rates of decay can be realized by Schlicht domains. More precisely,
let $\phi:(0,\infty)\to(0,\infty)$ be a nonincreasing function satisfying
\[
e^{-\lambda t}\lesssim\phi(t)\lesssim t^{-1/4},\qquad t\to\infty,
\]
Is any $\phi$ admissible? In other words, is there always a Schlicht
domain $V$ such that
\[
S_{V}(t)\sim\phi(t),\qquad t\to\infty?
\]
If not, characterize those admissible functions $\phi$.
\item \textbf{On Markowsky conjecture.} While \Cref{prop:mark} provides
a partial answer to Markowsky's conjecture near the critical exponent
$1/4$ , it is equally natural to investigate the other endpoint of
the interval. Indeed, recalling that, by \Cref{cor:log exit}, $\E_{0}(\log T_{U})<\infty$
for any Schlicht domain $U$, and 
\begin{equation}
\lim_{p\downarrow0}\frac{\E_{0}(T^{p}_{U})-1}{p}=\E_{0}(\log T_{U}),\label{eq:log of T}
\end{equation}
we observe that an affirmative answer to Markowsky's conjecture would
imply the following logarithmic comparison
\[
\E_{0}(\log T_{U})\leq\E_{0}(\log T_{K}).
\]
We further conjecture that equality holds if and only if $U$ is a
rotation of the Koebe domain. McConnell's moment inequality, in the
form recorded by Markowsky \cite{Markowsky11}, gives
\[
\E_{0}(T^{p}_{\mathbb{D}})\leq\E_{0}(T^{p}_{U}),\qquad0<p<1/4.
\]
Subtracting one from both sides, dividing by $p$ and letting $p\downarrow0$,
we obtain, by $\eqref{eq:log of T}$,
\[
\E_{0}(\log T_{\mathbb{D}})\leq\E_{0}(\log T_{U}).
\]
We are thus led to the following particularly appealing logarithmic
extremal problem
\[
\underbrace{\E_{0}(\log T_{\mathbb{D}})\leq\E_{0}(\log T_{U})}_{\text{Established}}\underbrace{\leq\E_{0}(\log T_{K})}_{\text{Conjectured}}.
\]
\end{enumerate}

\appendix

\section{Proofs of auxiliary results }\label{sec:Remaining-proofs}

\subsection{Green functions and exit-time estimates}
\begin{proof}[Proof of \Cref{lem:greenbound}]
 Put $w=f(z)$ and $r=|z|$. The growth theorem \cite{Duren83} gives
$|f(z)|\le r/(1-r)^{2}$, so 
\[
\pi\sqrt{|w|}G_{U}(0,w)\le\frac{\sqrt{r}(-\log r)}{1-r}\le1.
\]
This proves \eqref{eq:universalgreen}. For the refinement, use instead
\[
\pi\sqrt{|w|}G_{U}(0,w)\le\bigl((1-r)^{2}M(r,f)\bigr)^{1/2}\frac{(-\log r)}{1-r}.
\]
As $|w|\to\infty$, necessarily $r\to1$. The right-hand side tends
to $\sqrt{\alpha(f)}$, independently of the argument of $z$. Bounded
domains cause no difficulty: their Green functions are extended by
zero outside the domain, and the assertion at infinity is then immediate. 
\end{proof}

\begin{proof}[Proof of \Cref{lem:occupation}]
 The occupation formula and domain monotonicity of Green functions
give 
\[
\mathbf{E}_{0}(\sigma_{R})\le\int_{V\cap B_{R}}G_{V}(0,w)\dd A(w).
\]
Inequality \eqref{eq:universalgreen} implies 
\[
\mathbf{E}_{0}(\sigma_{R})\le\frac{1}{\pi}\int_{B_{R}}|w|^{-1/2}\dd A(w)=\frac{4}{3}R^{3/2},
\]
which proves \eqref{eq:occupation}. Since $\sigma_{R}\le T_{B_{R}}$,
optional stopping, first at $\sigma_{R}\wedge n$ and then by bounded
convergence for the stopped position applied to the martingale $|B_{t}|^{2}-2t$,
yields 
\[
\mathbf{E}_{0}(|B_{\sigma_{R}}|^{2})=2\mathbf{E}_{0}(\sigma_{R}).
\]
On $\{T_{B_{R}}<T_{V}\}$ the stopped modulus is $R$, proving \eqref{eq:circleescape}.
If $T_{V}>t$ but $\sigma_{R}\le t$, the path has left the disc before
leaving $V$. This proves \eqref{eq:truncgeneral}; and applying Markov's
inequality to $\sigma_{R}$ gives \eqref{eq:survbound}. Setting $t=R^{2}$
proves \eqref{eq:weakbound}. 
\end{proof}

\subsection{Conformal scaling and truncated Green functions}

\begin{proof}[Proof of \Cref{prop:scaledgreen}]
 For a direct application of the kernel theorem, write $r=1-\varepsilon$
and consider the univalent maps on the unit disc 
\[
\Phi_{\varepsilon}(\zeta)=F_{\varepsilon}\left(\frac{1-\zeta}{1+r\zeta}\right).
\]
We have 
\[
\Phi_{\varepsilon}(0)=1
\]
and $\Phi_{\varepsilon}$ converges locally uniformly to 
\[
\Phi(\zeta)=\left(\frac{1+\zeta}{1-\zeta}\right)^{2},
\]
which maps $\D$ conformally onto $S$ ($\Phi:\xi\longmapsto w=\frac{1+\zeta}{1-\zeta}\longmapsto w^{2}$).
The Carathéodory kernel theorem, including convergence of the inverse
maps, now gives the asserted domain convergence; see \cite{Pommerenke92}.
Now, let $W_{\varepsilon}=F^{-1}_{\varepsilon}$. Locally on $S$,
inverse convergence gives $W_{\varepsilon}(z)\to z^{-1/2}$. The inverse
of the original map at $a_{\varepsilon}z$ is $1-\varepsilon W_{\varepsilon}(z)$,
i.e 
\[
f^{-1}(a_{\varepsilon}z)=1-\varepsilon W_{\varepsilon}(z).
\]
So \eqref{eq:greenconformal} yields 
\[
g_{\varepsilon}(z)=-\frac{1}{\pi\varepsilon}\log|1-\varepsilon W_{\varepsilon}(z)|\longrightarrow\frac{1}{\pi}\Ree(z^{-1/2}).
\]
Finally, scaling invariance of the planar Green function and \eqref{eq:universalgreen}
imply 
\[
g_{\varepsilon}(z)\le\frac{1}{\pi\varepsilon\sqrt{|a_{\varepsilon}|}}|z|^{-1/2}.
\]
Since $\varepsilon\sqrt{|a_{\varepsilon}|}\to\sqrt{\alpha}>0$, for
all sufficiently small $\varepsilon$ we have
\[
\varepsilon\sqrt{|a_{\varepsilon}|}\geq\frac{\sqrt{\alpha}}{2}.
\]
Consequently,
\[
0\leq g_{\varepsilon}(z)\leq\frac{2}{\pi\sqrt{\alpha}}|z|^{-1/2},\qquad z\in\Omega_{\varepsilon}\setminus\{0\},
\]
which proves $\eqref{eq:scaledbound}$ with $C_{\alpha}=\frac{2}{\pi\sqrt{\alpha}}$. 
\end{proof}

\begin{proof}[Proof of \Cref{lem:truncatedgreen}]
 By domain monotonicity and \eqref{eq:scaledbound}, 
\begin{equation}
0\le v_{\varepsilon,\eta}(z)\le g_{\varepsilon}(z)\le C_{\alpha}|z|^{-1/2}.\label{eq:vbound}
\end{equation}
On compact subsets of $D_{\eta}$, these functions are eventually
harmonic and locally bounded. Every sequence therefore has a locally
uniformly convergent subsequence. Let $v$ be one such limit. \Cref{prop:scaledgreen}
gives 
\begin{equation}
0\le v\le h\quad\text{on }D_{\eta}.\label{eq:vlimitbound}
\end{equation}
In particular, $v$ has boundary limit zero on each bank of the slit
away from its tip. The difference 
\[
q_{\varepsilon}(z)=g_{\varepsilon}(z)-v_{\varepsilon,\eta}(z)
\]
extends harmonically across zero in $D_{\varepsilon,\eta}$. Note
that $q_{\varepsilon}$ measures the Green function lost by truncating
the domain.The Green-function stopping identity, or the maximum principle
applied to this difference, gives 
\begin{equation}
0\le q_{\varepsilon}\le C_{\alpha}\eta^{-1/2}.\label{eq:qbound}
\end{equation}
Indeed, on the part of the boundary inherited from $\Omega_{\varepsilon}$
both Green functions vanish, while on the outer circle the full normalized
Green function is at most $C_{\alpha}\eta^{-1/2}$. Hence $h-v$ is
a bounded harmonic function on $D_{\eta}$. To identify the outer
boundary values of $v$, work in the annular part $\eta/2<|z|<\eta$.
The radial harmonic function 
\[
b_{\eta}(z)=\frac{C_{\alpha}\sqrt{2}}{\sqrt{\eta}}\frac{\log(\eta/|z|)}{\log2}
\]
dominates $v_{\varepsilon,\eta}$ on the inner circle, vanishes on
the outer circle, and is nonnegative on all remaining boundary pieces.
The maximum principle gives $v_{\varepsilon,\eta}\le b_{\eta}$ in
that annular part. Passing to the limit shows that $v$ tends to zero
on $|z|=\eta$.

The bounded harmonic function $h-v$ consequently has boundary value
$h$ on the outer circle and zero on the slit away from zero. These
are precisely the boundary values of 
\[
q(z)=\frac{1}{\pi\eta}\Ree\sqrt{z}.
\]
Uniqueness holds despite the exceptional boundary point zero. Let
$w$ be the bounded difference of two candidates. For fixed $\delta>0$,
the barrier $\delta\log(\eta/|z|)$ dominates $|w|$ on $|z|=\rho$
when $\rho$ is sufficiently small. Apply the maximum principle to
both $w$ and $-w$ on $D_{\eta}\setminus\overline{B_{\rho}}$. Letting
$\rho\downarrow0$ and then $\delta\downarrow0$ gives $w=0$. Thus
$h-v=q$, identifying $v=h_{\eta}$.

Every subsequential limit is the same. This proves local uniform convergence.
Since $D_{\eta}$ fills $B_{\eta}$ except for a set of planar measure
zero $\{x\in\mathbb{R}|-\eta<x\leq0\}$, it also proves almost-everywhere
convergence on $B_{\eta}$. The square of the bound in \eqref{eq:vbound}
is integrable there, because 
\[
\int_{B_{\eta}}|z|^{-1}\dd A(z)=2\pi\eta<\infty.
\]
Dominated convergence proves the $L^{2}$ assertion. 
\end{proof}

\subsection{Convergence of killed semigroups}

\begin{proof}[Proof of \Cref{lem:semigroups}]
 For distinct fixed $x,y\in D_{\eta}$, the ordinary Green functions
converge: 
\[
G_{D_{\varepsilon,\eta}}(x,y)\longrightarrow G_{D_{\eta}}(x,y).
\]
This follows from the kernel theorem applied to the conformal maps
based at $1$ and from the explicit disc Green formula. Both points
are eventually interior points of $D_{\varepsilon,\eta}$, so this
is a fixed-pole application of that theorem. As $B_{\eta}\setminus D_{\eta}$
has measure zero, convergence holds almost everywhere on $B_{\eta}\times B_{\eta}$.
Domain monotonicity supplies a square-integrable dominator. In fact,
\[
0\le G_{D_{\varepsilon,\eta}}(x,y)\le G_{B_{\eta}}(x,y)=\frac{1}{\pi}\log\left|\frac{\eta^{2}-\overline{x}y}{\eta(x-y)}\right|\le\frac{1}{\pi}\log\frac{2\eta}{|x-y|}.
\]
The last expression has a square-integrable logarithmic singularity
on $B_{\eta}\times B_{\eta}$. Dominated convergence gives 
\[
\|\mathcal{G}_{D_{\varepsilon,\eta}}-\mathcal{G}_{D_{\eta}}\|_{\mathrm{HS}}\longrightarrow0,
\]
where $\text{HS}$ stands for the Hilbert Schmidt norm (see \Cref{sec:Notation-and-standard}),
and hence convergence in operator norm. All these operators have spectra
in a fixed bounded interval $[0,L]$.

For $t>0$, the function 
\[
\varphi_{t}(s)=\begin{cases}
e^{-t/s}, & s>0,\\
0, & s=0,
\end{cases}
\]
is continuous on $[0,L]$. Uniform polynomial approximation and operator-norm
convergence therefore imply 
\[
\varphi_{t}(\mathcal{G}_{D_{\varepsilon,\eta}})\longrightarrow\varphi_{t}(\mathcal{G}_{D_{\eta}})\quad\text{in operator norm}.
\]
On the subspace $L^{2}(V)$ the operator $\varphi_{t}(\mathcal{G}_{V})$
is $e^{-tA_{V}}$, and it is zero on $L^{2}(B_{\eta}\setminus V)$.
It is therefore exactly $P^{V}_{t}$. This proves \eqref{eq:semigroupconv}.
Applying the operators to $\mathbf{1}_{B_{\eta}}$ proves the survival-function
assertion. 
\end{proof}

\subsection{Estimates at arbitrary starting points}
\begin{proof}[Proof of \Cref{kernel:three-piece} ]
 Put $s=t/3$. A Brownian path that starts at $x$ and survives in
$V$ until time $t$ has intermediate positions $z=B_{s}$ and $w=B_{2s}$.
Applying the semigroup property at these two times gives
\[
p_{V}(t,x,y)=\int_{V}\int_{V}p_{V}(s,x,z)p_{V}(s,z,w)p_{V}(s,w,y)\,dA(w)\,dA(z).
\]
We bound the middle factor uniformly in $z$ and $w$. On the other
hand, the transition probability is bounded by the free heat kernel,
i.e.
\[
p_{V}(s,z,w)\le p_{\mathbb{C}}(s,z,w)=\frac{1}{2\pi s}\exp\!\left(-\frac{|z-w|^{2}}{2s}\right)\le\frac{1}{2\pi s}=\frac{3}{2\pi t}.
\]
We obtain
\[
p_{V}(t,x,y)\le\frac{3}{2\pi t}\left(\int_{V}p_{V}(s,x,z)\,dA(z)\right)\left(\int_{V}p_{V}(s,w,y)\,dA(w)\right).
\]
The first integral is the probability $S_{V}(s,x)$ of surviving for
time $s$ when starting at $x$. By symmetry (see\cite{Chung}), $p_{V}(s,w,y)=p_{V}(s,y,w)$,
thus
\[
p_{V}(t,x,y)\le\frac{3}{2\pi t}S_{V}(t/3,x)S_{V}(t/3,y).
\]
Substitution of \eqref{spatial:centered-survival} proves \eqref{kernel:centered-bound}. 
\end{proof}

\subsection{Green operators and heat-kernel estimates}
\begin{proof}[Proof of \Cref{kernel:moving-columns}]
 Write $a=f^{-1}(x)$ and let $W_{\varepsilon}$ be the inverse map
used in \Cref{prop:scaledgreen}. The disc Green formula gives, locally
on $S$, 
\begin{align*}
g_{\varepsilon,x}(z) & :=\varepsilon^{-1}G_{\Omega_{\varepsilon}}(x_{\varepsilon},z)\\
 & =-\frac{1}{\pi\varepsilon}\log\left|\frac{1-\varepsilon W_{\varepsilon}(z)-a}{1-\bar{a}(1-\varepsilon W_{\varepsilon}(z))}\right|\longrightarrow\frac{1-|a|^{2}}{|1-a|^{2}}\,h(z)=H_{U}(x)h(z).
\end{align*}
Here the first-order expansion of the logarithm at the boundary point
$1$ supplies the real factor $(1-|a|^{2})/|1-a|^{2}$, and $W_{\varepsilon}(z)\to z^{-1/2}$
locally uniformly. The centered Green estimate \eqref{spatial:centered-green}
yields 
\begin{equation}
0\le v_{\varepsilon,x}(z)\le g_{\varepsilon,x}(z)\le\frac{\sqrt{r_{U}(x)}}{\pi\varepsilon\sqrt{|a_{\varepsilon}|}}|z-x_{\varepsilon}|^{-1/2}\le C_{x}|z-x_{\varepsilon}|^{-1/2}.\label{kernel:moving-dominator}
\end{equation}
The constant may depend on $f$ and $x$, but is independent of $\eta$
and of all sufficiently small $\varepsilon$. To avoid repeating the
boundary arguments of \Cref{lem:truncatedgreen}, put
\[
q_{\varepsilon,x}=g_{\varepsilon,x}-v_{\varepsilon,x},\qquad q_{\varepsilon,0}=g_{\varepsilon}-v_{\varepsilon,\eta}.
\]
Both differences extend harmonically across their respective poles
in $D_{\varepsilon,\eta}$. Since both vanish on the boundary inherited
from $\Omega_{\varepsilon}$, the maximum principle gives
\[
|q_{\varepsilon,x}(z)-H_{U}(x)q_{\varepsilon,0}(z)|\leq\int_{\partial B_{\eta}}|g_{\varepsilon,x}(\zeta)-H_{U}(x)g_{\varepsilon}(\zeta)|\,\omega_{B_{\eta}}(z,d\zeta),
\]
where the Green functions are extended by zero outside their domains.
The integrand is uniformly bounded on the outer circle and converges
to zero everywhere except possibly at $-\eta$. Since the Poisson
kernel of $B_{\eta}$ is uniformly bounded when $z$ ranges over a
compact subset of $B_{\eta}$, dominated convergence yields
\[
q_{\varepsilon,x}-H_{U}(x)q_{\varepsilon,0}\longrightarrow0
\]
locally uniformly on $D_{\eta}$. Consequently,
\[
v_{\varepsilon,x}-H_{U}(x)v_{\varepsilon,\eta}\longrightarrow0
\]
locally uniformly on $D_{\eta}$. \cref{lem:truncatedgreen} now gives
\[
v_{\varepsilon,x}(z)\longrightarrow H_{U}(x)h_{\eta}(z).
\]
To obtain $L^{2}$ convergence, a common pointwise dominator at the
moving pole is unnecessary. If $|x_{\varepsilon}|<\delta$, then 
\begin{equation}
\int_{B_{\delta}}|z-x_{\varepsilon}|^{-1}\dd A(z)\le\int_{B_{2\delta}}|w|^{-1}\dd A(w)=4\pi\delta.\label{kernel:small-disk}
\end{equation}
Thus \eqref{kernel:moving-dominator} gives uniformly small squared
integrals on $B_{\delta}$. On $B_{\eta}\setminus B_{\delta}$, the
bound is uniform for $|x_{\varepsilon}|<\delta/2$, and local convergence
holds almost everywhere because the missing slit has zero area. Dominated
convergence on this latter set, followed by $\delta\downarrow0$,
proves \eqref{kernel:column-limit}. 
\end{proof}

\begin{proof}[Proof of \Cref{kernel:bounded-limit}]
 On the common bounded spectral interval for the Green operators,
define 
\[
\Psi_{t}(s)=\begin{cases}
s^{-2}e^{-t/s}, & s>0,\\
0, & s=0.
\end{cases}
\]
This function is continuous at zero. \Cref{lem:semigroups} and its
polynomial-approximation argument therefore give 
\[
\Psi_{t}(\mathcal{G}_{D_{\varepsilon,\eta}})\longrightarrow\Psi_{t}(\mathcal{G}_{D_{\eta}})\quad\text{in operator norm\ on }L^{2}(B_{\eta}).
\]
For a bounded domain $D$ and interior points $\xi,\zeta$, the exact
identity is 
\begin{equation}
p_{D}(t,\xi,\zeta)=\left\langle G_{D}(\xi,\cdot),\Psi_{t}(\mathcal{G}_{D})G_{D}(\zeta,\cdot)\right\rangle .\label{kernel:Green-pairing}
\end{equation}
Here is a justification at every specified interior point. For $s>0$,
symmetry, the semigroup property, and the free-kernel bound give 
\[
\|p_{D}(s,\xi,\cdot)\|^{2}_{2}=p_{D}(2s,\xi,\xi)\le\frac{1}{4\pi s}.
\]
Let $(\lambda_{j},e_{j})$ be a real orthonormal eigenbasis for $A_{D}=-\tfrac{1}{2}\Delta_{D}$.
Interior continuity upgrades the semigroup identity for $e_{j}$ to
every interior point, so the coefficients of this heat-kernel row
are $e^{-s\lambda_{j}}e_{j}(\xi)$. The rows are integrable in $L^{2}(D)$
over $s\in(0,\infty)$: the displayed bound handles $s\le1$, and
the spectral gap on the bounded domain gives exponential decay for
$s\ge1$. Their integral is the Green column, whose coefficients are
consequently $\lambda^{-1}_{j}e_{j}(\xi)$. Thus the bounded operator
$A_{D}e^{-tA_{D}/2}$ maps that column to $p_{D}(t/2,\xi,\cdot)$.
Pairing the two rows, using the semigroup property and 
\[
(A_{D}e^{-tA_{D}/2})^{2}=\Psi_{t}(\mathcal{G}_{D})\quad\mathrm{on}\ L^{2}(D),
\]
proves \eqref{kernel:Green-pairing} at all interior points.

Apply \eqref{kernel:Green-pairing} with the scaled points and divide
by $\varepsilon^{2}$. \Cref{kernel:moving-columns} and operator-norm
convergence show that the limit is 
\[
H_{U}(x)H_{U}(y)\left\langle h_{\eta},\Psi_{t}(\mathcal{G}_{D_{\eta}})h_{\eta}\right\rangle .
\]
The last inner product defines $J_{\eta}(t)$ and depends only on
$\eta$ and $t$. 
\end{proof}

\begin{proof}[Proof of \Cref{kernel:truncation}]

First extend the survival truncation estimate to the starting point
$x_{\varepsilon}$. Fix a compact path from zero to $x$ in $U$.
Its scaled image is inside $B_{2}$ eventually, so $x_{\varepsilon}$
belongs to $D_{\varepsilon,\eta}$ simultaneously for all $\eta>2$.
Take also $|x_{\varepsilon}|<1$. Since $\eta>2$, we have
\[
B(x_{\varepsilon},\eta/2)\subset B_{\eta}.
\]
Put
\[
V_{x}=\frac{U-x}{r_{U}(x)},\qquad R_{\varepsilon}=\frac{\eta|a_{\varepsilon}|}{2r_{U}(x)}.
\]
Then $V_{x}$ is a Schlicht domain. By Brownian scaling, rotational
invariance and \Cref{lem:occupation}, we obtain
\begin{equation}
\begin{alignedat}{1}0 & \leq S_{\Omega_{\varepsilon}}(s,x_{\varepsilon})-S_{D_{\varepsilon,\eta}}(s,x_{\varepsilon})\\
 & \leq\mathbf{P}_{x_{\varepsilon}}(T_{B_{\eta}}<T_{\Omega_{\varepsilon}})\\
 & \leq\mathbf{P}_{x_{\varepsilon}}(T_{B(x_{\varepsilon},\eta/2)}<T_{\Omega_{\varepsilon}})\\
 & =\mathbf{P}_{0}(T_{B_{R_{\varepsilon}}}<T_{V_{x}})\\
 & \leq\frac{8}{3\sqrt{R_{\varepsilon}}}\\
 & \leq C_{x}\frac{\varepsilon}{\sqrt{\eta}},
\end{alignedat}
\label{kernel:survival-truncation}
\end{equation}
where the last inequality follows from $\varepsilon^{2}|a_{\varepsilon}|\to\alpha>0$.
The same estimate holds with $y$ in place of $x$. For nested domains
$D\subset\Omega$, extend their kernels by zero to the same plane.
Subtract their half-time semigroup identities and insert one mixed
product. Domain monotonicity, nonnegativity and symmetry give 
\begin{align*}
p_{\Omega}(t,\xi,\zeta)-p_{D}(t,\xi,\zeta) & \le\sup_{z}p_{\Omega}(t/2,z,\zeta)\bigl(S_{\Omega}(t/2,\xi)-S_{D}(t/2,\xi)\bigr)\\
 & \quad+\sup_{z}p_{\Omega}(t/2,\xi,z)\bigl(S_{\Omega}(t/2,\zeta)-S_{D}(t/2,\zeta)\bigr).
\end{align*}
Another semigroup split, and the free-kernel bound, show that 
\[
\sup_{z}p_{\Omega_{\varepsilon}}(t/2,z,y_{\varepsilon})\le\frac{2}{\pi t}S_{\Omega_{\varepsilon}}(t/4,y_{\varepsilon})=\frac{2}{\pi t}S_{U}(|a_{\varepsilon}|^{2}t/4,y)\le C_{y,t}\varepsilon.
\]
The last step follows from \eqref{spatial:centered-survival} and
$|a_{\varepsilon}|\sim\alpha\varepsilon^{-2}$. Combining these estimates
with \eqref{kernel:survival-truncation} proves \eqref{kernel:truncation-bound}. 
\end{proof}

\section*{Acknowledgements}

The author acknowledges assistance from OpenAI's ChatGPT and Codex
in reviewing the literature, and helping in computation. \textbf{The
author assumes full responsibility for its contents.}

\end{document}